\documentclass[11pt,a4paper]{article}
\usepackage[utf8]{inputenc}
\usepackage[T1]{fontenc}
\usepackage{lmodern,amsmath,amssymb,amsthm,mathtools}
\usepackage[a4paper,top=27mm,bottom=26mm,left=28mm,right=28mm,headheight=15pt,headsep=13pt]{geometry}
\usepackage{microtype,booktabs,array,enumitem,fancyhdr,xcolor}
\usepackage{tikz}
\usetikzlibrary{arrows.meta}
\definecolor{ink}{HTML}{183448}
\definecolor{accent}{HTML}{006969}
\usepackage[colorlinks=true,linkcolor=ink,citecolor=accent,urlcolor=accent,bookmarksnumbered=true]{hyperref}
\hypersetup{pdftitle={One equality test over the complex numbers: Nullsack and irreducible hypersurfaces},
 pdfauthor={Mihai Prunescu and Radu Negulescu},
 pdfsubject={Version 3. Equality tests, algebraic closure and orderable domains in unit-cost computation}}
\newtheoremstyle{mathpaper}{8pt plus 2pt minus 1pt}{6pt plus 1pt}{\itshape}{}%
 {\bfseries\color{ink}}{.}{.46em}{}
\theoremstyle{mathpaper}
\newtheorem{theorem}{Theorem}[section]
\newtheorem{lemma}[theorem]{Lemma}
\newtheorem{corollary}[theorem]{Corollary}
\newtheorem{proposition}[theorem]{Proposition}
\theoremstyle{definition}
\newtheorem{definition}[theorem]{Definition}
\newtheorem{example}[theorem]{Example}
\newcommand{\lead}[1]{\par\smallskip\noindent\textbf{#1.}\enspace\ignorespaces}
\newcommand{\C}{\mathbb C}
\newcommand{\Z}{\mathbb Z}
\newcommand{\Q}{\mathbb Q}
\newcommand{\R}{\mathbb R}
\newcommand{\Pc}{\mathsf P_{\C}}
\newcommand{\Bpc}{\mathsf{NBP}_{\C}}
\newcommand{\Npc}{\mathsf{NP}_{\C}}
\newcommand{\Po}{\mathsf P_{\C}^{[1]}}
\newcommand{\Bo}{\mathsf{NBP}_{\C}^{[1]}}
\newcommand{\No}{\mathsf{NP}_{\C}^{[1]}}
\newcommand{\Nt}{\mathsf{NP}_{\C}^{[2]}}
\newcommand{\DP}{\mathsf{P}_{D}}
\newcommand{\DB}{\mathsf{NBP}_{D}}
\newcommand{\DN}{\mathsf{NP}_{D}}
\newcommand{\KP}{\mathsf{P}_{K}}
\newcommand{\KB}{\mathsf{NBP}_{K}}
\newcommand{\KN}{\mathsf{NP}_{K}}
\newcommand{\Per}{\operatorname{Per}}
\newcommand{\HC}{\operatorname{HC}}
\newcommand{\slot}{\mathcal A}
\newcommand{\rate}{\Lambda}
\newcommand{\strong}{\Gamma}
\newcommand{\sgnset}{\{-1,1\}}
\newcommand{\V}{\mathcal V}
\newcommand{\LP}[1]{\underline L_{\C}^{[#1]}}

\newcommand{\iu}{\mathrm i}
\newcommand{\Sym}{\mathfrak S}
\newcommand{\Sg}{\mathsf{RootSum}}
\newcommand{\Quad}{\mathsf{Quad}}
\newcommand{\Cy}{\mathsf{Cyc}}
\numberwithin{equation}{section}
\setlist{itemsep=3pt,topsep=4pt,parsep=0pt,leftmargin=1.65em}
\renewcommand{\arraystretch}{1.13}
\begin{document}
\thispagestyle{plain}
\pdfbookmark[1]{Title and abstract}{title}
\begin{center}
{\LARGE\bfseries\color{ink} One equality test over the complex numbers\par}
\vspace{12pt}
{\large Mihai Prunescu  \qquad Radu Negulescu \par}
\vspace{5pt}
{\small 15 December 2026}
\end{center}
\begin{abstract}
We study unit-cost computation with addition, subtraction,
multiplication and equality. With at most one test per computation,
deterministic polynomial time over \(\C\) is strictly contained in
polynomial time with complex witnesses, which is strictly contained
in polynomial time with Boolean guesses. A complex witness consists of arbitrary
field elements. The Boolean verifier receives actual bits. Nullsack separates the two witness conventions.
Every polynomial defining its complex zero set requires
\(2^{\Omega((\log n)^{3/2}/(\log\log n)^{1/4})}\) arithmetic gates,
uniformly in the positive multiplicities of its linear factors.
An irreducible cyclic family can be verified with one complex
witness and two tests. A single derivative of any defining equation
recovers the permanent exactly, ruling out polynomial-time Boolean
verification with one test.

Over infinite fields that are not algebraically closed, the two
one-test witness classes occur in the reverse order. Two tests
suffice for unrestricted Boolean verification, and one suffices
for unrestricted field verification. Over orderable domains we
give an exact criterion for one test to suffice with domain
witnesses. The two one-test witness classes can be incomparable.
For every infinite integral domain \(D\) other than an algebraically
closed field, we obtain \(\DP\subseteq\DB\subsetneq\DN\), hence
\(\DP\ne\DN\), with polynomially many tests. The only relation
available to the program is equality.
\end{abstract}
\noindent{\small\textbf{Mathematics Subject Classification (2020).}
Primary 68Q17, 68Q06. Secondary 68Q15, 15A15.\par}
\noindent{\small\textbf{Keywords.} Unit-cost computation, Boolean guesses, arithmetic circuits, Nullsack, permanent.\par}

\section{Introduction}

Blum, Shub and Smale \cite{BSS} and the monograph of Blum, Cucker,
Shub and Smale \cite{BCSS} put a simple question at the centre of
unit-cost complexity. If the elementary operations of a field cost
one step each, how much can guessing save? A useful example is a list of
numbers \(x_1,\ldots,x_n\). To certify that a nonempty sublist sums to
zero, one can specify its indices, add the indicated numbers and check
the result once. We call this problem \emph{Nullsack}. How expensive
is it to do without the list of indices if one still has only one test?

Work on restricted real machines by Meer \cite{Meer}, the
model-theoretic perspective of Poizat \cite{Poizat}, and Koiran's
study of addition and order \cite{Koiran} give different ways of
approaching this question. The geometric difficulty changes as soon
as one permits multiplication. A nonzero affine linear function
vanishing on a hyperplane must be proportional to its equation,
as one sees by making that equation a coordinate. A polynomial
can vanish on every one of exponentially many hyperplanes.
Even in a single variable, \(r\) squarings followed by one subtraction
produce \(t^{2^r}-1\), with \(2^r\) distinct complex zeros.
Counting components alone will therefore miss the cost of specifying
\emph{which} components occur.

Fournier and Koiran \cite{FK,FK2} examined how restrictions on the
arithmetic and on comparisons affect lower bounds. Their discussion
of complex Knapsack and of a path followed on a dense set
\cite[\S4.1]{FK} is particularly relevant here. Prunescu
\cite{Group} studied the additive version over infinite abelian groups.
There is also a ring where both unrestricted inclusions are strict.
We recall the precise class comparison for perspective.

\begin{theorem}[Prunescu {\cite[Theorem 3.1]{Ring}}, class comparison]
In the unit-cost ring model with equality, constants and binary
nondeterminism for \(\mathsf{NBP}\), let
\(R=\Z[\epsilon]/(\epsilon^2)\).
With unrestricted polynomially many tests,
\[
 \mathsf P_R\subsetneq\mathsf{NBP}_R\subsetneq\mathsf{NP}_R .
\]
\end{theorem}

In particular, \(\mathsf P_R\ne\mathsf{NP}_R\) for this ring.
The example explains why the choice of structure matters. For
\(a,b,c,d\in\Z\) one has
\((a+b\epsilon)(c+d\epsilon)=ac+(ad+bc)\epsilon\).
When varying data occur only in the coefficients of \(\epsilon\),
multiplication preserves affine dependence on those data. In \(\C\)
the only element of square zero is zero. We use the ring theorem
solely for historical comparison. Our proofs over \(\C\) start with
the constraint on the number of tests.

Two changes of representation will be important. Prunescu
\cite{Symmetric} proposed specifying a list by its elementary symmetric
functions. A guessed subset of positions then has no immediate
meaning until a list of roots has been supplied. In a second version,
the data are the squares of the summands. Choosing a square root of
each datum is an algebraic witness problem. Both representations
place symmetries on any equation computed from the data.

For ordinary Nullsack the most direct equation is
\[
 N_n(x)=\prod_{\varnothing\ne S\subseteq[n]}h_S(x),
 \qquad h_S(x)=\sum_{i\in S}x_i,\qquad [n]=\{1,\ldots,n\}.
\]
Here \(n\ge1\). The corresponding \emph{Knapsack} question on
\(x_1,\ldots,x_n,a\) asks whether \(h_S(x)=a\) for some nonempty
\(S\subseteq[n]\). Zero is allowed as a target. We indicate separately
what changes if the empty subset is allowed.
Rybalov \cite[slide 22]{Rybalov} asked about the cost of constructing
the product. Prunescu \cite{Pru} showed how a small circuit computing the
product exactly would give small circuits approximating the permanent,
a polynomial central to Valiant's algebraic complexity theory
\cite{Valiant}. The distinction between constructing \(N_n\) and testing
membership in its zero set is essential. For example, already at
\(n=2\) one can test \(x_1^7 x_2^{11}(x_1+x_2)^3=0\).
No positive multiplicity is excluded by correctness.

Our first proof deals with all these multiplicities simultaneously.
A logarithmic derivative converts them into weights. We select a
family of subset sums whose weights occupy the entries of a tensor
indexed by consistent edge labels of a graph. A Euclidean invariant
from \cite{geo,paths} gives the same lower bound for every choice of
nonzero weights. The normalization of weights in this argument takes
place in a proof about tensors. It costs no arithmetic gates because
the deciding circuit is never asked to compute those weights separately.

In our other proofs the geometry of the equation forces equal
multiplicities on a suitable family of factors. We can then use the
permanent bound of \cite{OAI}. For a cyclic family we recover the
permanent by exact differentiation at a single point. This last proof
uses neither the graph construction nor an approximation argument.
We state the results from the literature where they enter the proofs,
including the precise approximation convention. The quantitative estimates depend on the indicated written preprints.
Section~\ref{s:limits} also checks an independent permanent bound
from \cite{Claude}.

The ground domain also determines what can be checked in one
comparison. For real \(u,v\) the equation \(u^2+v^2=0\) checks
\(u=v=0\). For complex \(u,v\) it accepts \((1,\iu)\) as well.
Even over the reals this method does not check the mixed condition
\(u=0,\ v\ne0\). A field witness can certify the second requirement
by supplying an inverse. A Boolean word can instead specify a
sequence of outcomes of earlier comparisons, which the verifier
must then check. Section~\ref{s:other} develops these observations
into precise hierarchies. We give direct proofs, including a
polynomial equation that distinguishes field witnesses from Boolean
words over every infinite field that is not algebraically closed.

Let \(D\) be such a field or an infinite integral domain that is
not a field. The distinction persists when we allow polynomially
many tests. In each case a single equation with a domain witness
defines a problem outside \(\DB\). A Boolean verifier can ignore
its guessed word and run any deterministic program. Consequently
\[
             \DP\subseteq\DB\subsetneq\DN,
             \qquad\text{hence}\qquad \DP\ne\DN .
\]
This includes orderable domains in the language of rings with
equality. Over \(\C\) the Boolean lower bounds in this article
require a restriction on the number of tests.

Section~\ref{s:model} defines the uniform programs and the circuits
used in the lower bounds. Section~\ref{s:main} states the main
complex separations. Sections~\ref{s:one}--\ref{s:cut} treat
multiplicities in Nullsack. Sections~\ref{s:per}--\ref{sec:quad}
use the permanent, with examples involving square roots, symmetric
coordinates, cyclic equations and quadratic systems.
Section~\ref{s:limits} explains which polynomial bounds pass to
characteristic-zero domains and where the argument for unrestricted
complex computation stops.

\section{Model of computation}\label{s:model}

\subsection{Data, constants and equality tests}

Let \(D\) be a commutative integral domain with \(0\ne1\). The main
case in Sections~\ref{s:main}--\ref{s:limits} is \(D=\C\).
A decision problem over \(D\) is a family \(L=(L_n)_{n\ge1}\),
where \(L_n\subseteq D^n\). The length of
\(x=(x_1,\ldots,x_n)\) is \(n\), independently of the values of
the coordinates. A family specified only at certain lengths is
taken to reject at all other lengths. The length conditions used
here can be recognized in polynomial time from \(n\).

\begin{definition}[Unit-cost computation]\label{d:model}
A uniform program has finite control, ordinary discrete work tapes,
and tapes holding elements of \(D\). It may use \(0,1\) and a fixed
finite list of further constants of \(D\), chosen with the program.
Its arithmetic operations are binary \(+,-,\times\). A test asks
whether two available elements of \(D\) are equal. Its two outcomes
are equality and inequality. Here and below \emph{inequality} means
disequality, \(u\ne v\).
\end{definition}

Each arithmetic operation, copy of a domain element, equality test
and elementary discrete step costs one unit. The program can move
a tape head one place in a step. Equivalently for the polynomial
bounds below, it may address a polynomially bounded array by a
discrete index, since a scan takes polynomial time. The length is
available to the discrete control. It may count loop iterations,
read Boolean guesses when these are allowed, and use outcomes of
previous tests. An element of \(D\) can affect control only through
a counted equality test. In particular there is no operation for
reading its digits, using it directly as an address, or treating
a final arithmetic value as a truth value. Division is absent.

A computation ends in a discrete state accepting or rejecting the
data. Polynomial time means a bound \(p(n)\) for one fixed polynomial
\(p\), on every computation at length \(n\), including computations
on incorrect witnesses. One may impose this bound by a clock that
rejects on timeout.

\begin{definition}[Orderable domains]\label{d:order}
A domain \(D\) is \emph{orderable} if it admits a total order
preserved by translation and for which the product of two positive
elements is positive. We may choose such an order in a proof.
The only relation tested by the program is equality, even when
\(D\) is orderable. In particular the statements about \(\R\)
in Section~\ref{s:other} concern its ring language.
\end{definition}

\subsection{The three kinds of computation}

\begin{definition}[Witnesses and polynomial time]\label{d:classes}
A verifier has access to the data \(x\) and, when permitted, to
a witness. Its witness length \(m(n)\) is a fixed polynomially bounded
function computable in polynomial time from \(n\). We distinguish
the following classes.
\begin{enumerate}[label=\textup{(\roman*)}]
\item \(\DP\) is deterministic polynomial time. The program has no
witness and accepts exactly the members of \(L_n\).
\item \(L\in\DB\) if there is a polynomial-time verifier \(V\)
such that
\[
        x\in L_n\ \Longleftrightarrow\
        \exists b\in\{0,1\}^{m(n)}\quad V(x,b)\text{ accepts}.
\]
The word \(b\) consists of genuine bits. Each bit can direct
discrete control or supply the corresponding ring constant \(0\)
or \(1\). Reading a bit costs time and uses no equality test on \(D\).
\item \(L\in\DN\) if there is a polynomial-time verifier \(V\)
such that
\[
        x\in L_n\ \Longleftrightarrow\
        \exists z\in D^{m(n)}\quad V(x,z)\text{ accepts}.
\]
The witness coordinates are arbitrary domain elements. No
additional discrete guesses are available. Reading \(z_i\) into an
arithmetic computation is allowed. Branching on its value requires
a test.
\end{enumerate}
\end{definition}

The convention on fixed witness length prevents the length itself
from encoding a free choice. With unrestricted polynomially many
tests one has
\begin{equation}\label{eq:basic-inclusions}
                    \DP\subseteq\DB\subseteq\DN .
\end{equation}
The first simulation ignores the Boolean word. In the second,
a domain verifier reads the proposed bits one by one. It tests
\(z_i=0\), and if necessary \(z_i=1\), rejecting if neither holds.
It can now follow the Boolean verifier's discrete control. This
uses at most \(2m(n)\) extra tests.

We will use the following consequence of \eqref{eq:basic-inclusions}
when reading the hierarchies in Section~\ref{s:other}.
\begin{equation}\label{eq:unrestricted-consequence}
     \DB\ne\DN \quad\Longrightarrow\quad \DP\ne\DN .
\end{equation}
Indeed, every problem in \(\DN\setminus\DB\) also lies outside
\(\DP\). The first inclusion in \eqref{eq:basic-inclusions} need
not be strict for this argument. Excluding Boolean verifiers with
only one test leaves open the possibility of a deterministic
algorithm using several tests.

\begin{definition}[At most \(r\) tests]\label{d:budget}
For each fixed nonnegative integer \(r\) the superscript \([r]\)
bounds the number of equality tests on each computation by \(r\).
This counts tests of the data, of witness coordinates and of all
quantities computed from them. Every possible witness must respect
the bound. The time bound remains polynomial.
\end{definition}

\begin{center}
\small
\renewcommand{\arraystretch}{1.32}
\begin{tabular}{@{}lccc@{}}
\toprule
Witness & At most one test & At most two tests & Polynomially many tests\\
\midrule
None          & \(\DP^{[1]}\) & \(\DP^{[2]}\) & \(\DP\)\\
Boolean word  & \(\DB^{[1]}\) & \(\DB^{[2]}\) & \(\DB\)\\
Tuple over \(D\) & \(\DN^{[1]}\) & \(\DN^{[2]}\) & \(\DN\)\\
\bottomrule
\end{tabular}
\end{center}

A program can leave a test unused. Thus each row gives inclusions
from left to right. In each column a deterministic verifier can
ignore either kind of witness. The relative positions of the
other two classes in the first column depend on \(D\). An example
of the distinction is a proposed bit \(b\) supplied as a domain
element. The equation \(b(b-1)=0\) certifies that \(b\) is a bit
because \(D\) is a domain. Testing this equation already spends
the entire budget of a one-test verifier.

\subsection{Arithmetic circuits and computation paths}

\begin{definition}[Gates, arrows and cost]\label{d:circuit}
An arithmetic circuit is a finite directed acyclic graph.
A gate of arity zero supplies a data coordinate, a witness coordinate
or a scalar. The arity is the number of input arrows. An arithmetic gate has arity two and carries one of
the labels \(+,-,\times\). Its two input arrows are ordered, so
the first and second arguments of a subtraction are specified.
Both input arrows may come from the same gate.
\end{definition}

Each output arrow of a gate carries that gate's value. Its
\emph{fanout} is the number of outgoing arrows, counting parallel
arrows separately. Fanout is unrestricted. A circuit has one or more
designated output gates. The \emph{subcircuit ending at \(v\)}
consists of \(v\) and all the gates and arrows used to compute its
value. Two such subcircuits may share gates. The size of an arithmetic
circuit is the number of arithmetic gates, counting each gate once
regardless of its fanout. We do not charge for gates of arity zero
in this size convention. Depth and intermediate degrees are
unrestricted.

\begin{example}[A shared subcircuit]\label{ex:fanout}
Compute \(p=x+y,\ q=p\cdot p,\ r=p-z,\ F=q+r\).
This circuit has four arithmetic gates. The addition gate computing
\(p\) has fanout three. Two of its output arrows are the two
input arrows of the multiplication gate and a third goes to the
subtraction gate. The subcircuits ending at \(q\) and \(r\) share
the addition gate. The three arrows leaving \(p\) are drawn in teal.
\begin{center}
\begin{tikzpicture}[x=1cm,y=1cm,
  source/.style={draw=ink!65,rounded corners=2pt,fill=ink!4,
                 minimum width=8mm,minimum height=6mm,font=\small},
  gate/.style={circle,draw=ink,fill=ink!6,minimum size=7.6mm,
               inner sep=0pt,text=ink},
  link/.style={-{Stealth[length=2.1mm]},draw=ink!85,line width=.6pt},
  shared/.style={link,draw=accent,line width=.95pt},
  val/.style={font=\small,text=ink,inner sep=2pt}]
  \node[source] (x) at (0,1.8) {\(x\)};
  \node[source] (y) at (0,.55) {\(y\)};
  \node[source] (z) at (2.65,-.95) {\(z\)};
  \node[gate] (p) at (2.65,1.18) {\(+\)};
  \node[gate] (q) at (6.2,1.82) {\(\times\)};
  \node[gate] (r) at (6.2,-.48) {\(-\)};
  \node[gate] (f) at (9.65,.67) {\(+\)};
  \draw[link] (x.east) -- (p.155);
  \draw[link] (y.east) -- (p.205);
  \draw[shared] (p.42) to[out=38,in=160] (q.152);
  \draw[shared] (p.0) to[out=-5,in=203] (q.205);
  \draw[shared] (p.318) -- (r.152);
  \draw[link] (z.east) -- (r.209);
  \draw[link] (q.338) -- (f.153);
  \draw[link] (r.22) -- (f.207);
  \node[val,above,xshift=-13pt,yshift=3pt] at (p.north) {\(p=x+y\)};
  \node[val,above] at (q.north) {\(q=p^2\)};
  \node[val,below] at (r.south) {\(r=p-z\)};
  \node[val,right] at (f.east) {\(F=q+r\)};
\end{tikzpicture}
\end{center}
\noindent A transformation that computes an additional
quantity for each gate, for instance a derivative, must preserve
this sharing to obtain a bound linear in the original size.
\end{example}

An equality gate compares the values on two input arrows and
passes the result to discrete control. We count each execution
of an equality gate as one test, separately from the arithmetic
size. One subtraction suffices to replace comparison of \(P\)
and \(Q\) by comparison of \(P-Q\) with zero. Along a fixed path,
successive executions of arithmetic instructions give successive
gates of a circuit. If an earlier result is read again, an output
arrow from the gate already computing it suffices.

\begin{lemma}[Fixing discrete choices]\label{l:fixword}
Fix a length and, for a Boolean verifier, fix the entire guessed
word. In the one-test model the accepted data are all points,
no points, a set \(F=0\), or a set \(F\ne0\), for one polynomial
\(F\). A computation with at most \(s\) arithmetic instructions on
the path to the comparison gives a circuit of at most \(s+1\)
arithmetic gates for \(F\). For a verifier with a domain witness the
same description applies to the joint tuple \((x,z)\) before
existential quantification over \(z\).
\end{lemma}
\begin{proof}
Before the first test, all discrete choices have been fixed. Each
available domain value is a polynomial in the coordinates, by induction
on the arithmetic gates. Take for \(F\) the difference at the first
comparison. After either outcome no further test can influence the
answer, so each outcome gives a fixed decision. If no test is made
the decision is constant. This gives the four cases and the size bound.
\end{proof}

A Boolean verifier accepts the union of the sets obtained by fixing
its words. For the arithmetic lower bounds we allow even an arbitrary
finite family of such one-test circuits at each length, each with
its own constants in \(D\). We bound the \emph{largest} arithmetic
size among them. This is a nonuniform lower bound. A uniform
polynomial-time Boolean verifier would give a family of this kind
with polynomial size per word, even if the number of words is
exponential. The uniform upper bounds will always be proved by
giving algorithms.

\section{Separations over the complex numbers}\label{s:main}

Until the discussion of other domains in Section~\ref{s:limits}
the decision problems are over \(\C\). In particular \(\Po,\Bo,\No\)
denote the first column of the table in Section~\ref{s:model} for
\(D=\C\). By a \emph{Boolean branch} we mean the computation for
one fixed Boolean word. A verifier is \emph{sound} when no word
accepts a no instance, and \emph{complete} when some word accepts
each yes instance. We use \emph{branch cost} for the arithmetic
size at this fixed word, allowing the additional subtraction in
Lemma~\ref{l:fixword} when indicated.

We use \(\log=\log_2\), with \(\ln\) denoting the natural logarithm.
For sufficiently large \(n\) put
\[
 \rate(n)=\frac{(\log n)^{3/2}}{(\log\log n)^{1/4}},
 \qquad
 \strong(n)=\frac{(\log n)^2}{(\log\log n)^2}.
\]
Both grow faster than \(\log n\). Bounds expressed with these functions
are asymptotic along the admissible lengths.

\begin{theorem}[One-test separations]\label{t:main}
Under Definitions~\ref{d:model}, \ref{d:classes} and~\ref{d:budget},
\[
 \boxed{\quad \Po\subsetneq\No\subsetneq\Bo\subsetneq\Npc .\quad}
\]
More precisely, the following assertions hold.
\begin{enumerate}[label=\textup{(\roman*)}]
\item Nullsack and Knapsack with a nonempty subset belong to
\(\Bo\). Any deterministic one-test solution requires
\(2^{\Omega(\rate(n))}\) arithmetic gates. This estimate holds for
every polynomial defining the required zero set.
\item Sums of complex square roots, their zero-target version,
the two symmetric subset-sum problems in Section~\ref{s:symmetric}
and common nonzero zeros of square systems of homogeneous quadratics
belong to \(\Npc\). Each requires \(2^{\Omega(\strong(n))}\)
gates on some branch of any Boolean one-test solution.
\item The cyclic family of Section~\ref{s:cyclic} has the same
Boolean one-test lower bound. It belongs to \(\Nt\) with one
complex witness. It also lies outside \(\No\).
\end{enumerate}
\end{theorem}

Proposition~\ref{p:grid} proves \(\Po\subsetneq\No\subseteq\Bo\).
Since \(\C\) is a domain, the simulation in
\eqref{eq:basic-inclusions} gives \(\Bo\subseteq\Bpc\subseteq\Npc\).
The remaining strictness assertions follow from the gate estimates
proved below.
In particular the statement makes no inclusion claim from \(\Bo\)
into \(\Nt\). The inclusion \(\Bo\subsetneq\Npc\) places a
one-test restriction on the Boolean verifier.
To deduce \(\Pc\ne\Npc\) from \eqref{eq:unrestricted-consequence}
one would need \(\Bpc\ne\Npc\).

\section{What can one equality certify?}\label{s:one}

For a polynomial \(P\) in \(n\) variables write
\(\V(P)=\{x\in\C^n:P(x)=0\}\).
In this article a proper hypersurface is the zero set of a nonconstant
polynomial, with neither the empty set nor the whole space allowed.
Two nonzero polynomials are \emph{associates} if one is a nonzero
constant times the other. We recall the elementary algebra behind
the passage from sets to equations.

\begin{lemma}[Polynomial facts]\label{l:algebra}
Over \(\C\) the following statements hold.
\begin{enumerate}[label=\textup{(\alph*)}]
\item A nonzero polynomial has a point where it is nonzero.
A nonconstant univariate polynomial splits into linear factors.
\item Polynomial rings in finitely many variables have unique
factorization up to order and associates.
\item If \(P\) is nonconstant and irreducible and
\(\V(P)\subseteq\V(Q)\), then \(P\mid Q\).
\end{enumerate}
\end{lemma}
\begin{proof}
A nonzero polynomial of one variable has at most its degree many
distinct roots by successive division by linear factors. Induct on the
number of variables by first specializing so that a nonzero coefficient
of the last variable stays nonzero. This works over any infinite field.
For splitting over \(\C\), the modulus of a nonconstant univariate
polynomial tends to infinity at infinity and attains a minimum at
some \(z_0\). If its value there were nonzero, dividing by that value
would give a local expansion \(1+ch^j+O(h^{j+1})\) at \(z_0+h\),
with \(j\ge1\) and \(c\ne0\). Choose a unit complex number \(v\)
with \(cv^j=-|c|\). Taking \(h=tv\) for small positive \(t\)
decreases the modulus. Thus there is a root, and division gives
splitting by induction.

For (b), suppose \(A\) already has unique factorization and write
\(K\) for its fraction field. Factor out the greatest common divisor
of the coefficients of a polynomial in \(A[t]\). The remaining
polynomial is called primitive. A product of two primitive polynomials
is primitive, since reduction modulo any prime of \(A\) gives a
product of two nonzero polynomials over a domain. Over \(K[t]\)
division with remainder gives the Euclidean algorithm, hence a
B\'ezout identity for relatively prime polynomials. An irreducible
therefore divides one factor of any product it divides, and induction
on degree gives unique factorization. Clear denominators in each
factor and remove its coefficient gcd. Two proportional primitive
polynomials over \(A\) differ by a unit of \(A\), as is seen by
comparing the powers of each prime in the proportionality constant.
This lifts factorization and uniqueness to \(A[t]\), including the
separate factorization of the coefficient gcd. Induct from the field.

For (c), the case \(Q=0\) is immediate. Choose a variable \(t\) in
which \(P\) has positive degree, and write \(x'\) for the other
variables. Then \(P\) is primitive in \(t\), and the preceding
argument shows that it stays irreducible over \(\C(x')[t]\).
If \(P\nmid Q\), they are relatively prime there. Clearing
denominators in a B\'ezout identity gives
\[
 U P+V Q=R(x'),\qquad R\ne0,
\]
with polynomial \(U,V\). By (a) specialize \(x'\) so that both \(R\)
and the leading coefficient of \(P\) in \(t\) stay nonzero. The
resulting positive-degree polynomial in \(t\) has a complex root by
(a). At that root \(Q\) cannot vanish, contrary to the inclusion.
\end{proof}

\begin{proposition}[A finite union of accepting branches]\label{p:path}
Let \(P_1,\ldots,P_r\) be pairwise nonassociate irreducible
nonconstant complex polynomials. Suppose that a finite family of
one-test branches accepts exactly \(\V(P_1\cdots P_r)\) by union.
After removing empty branches the comparison on each branch is
acceptance at \(F=0\), where
\begin{equation}
 F=c\prod_{i=1}^r P_i^{m_i},\qquad
 c\in\C^\times,\quad m_i\in\Z_{\ge0},\quad \sum_i m_i>0 .
 \label{eq:branch}
\end{equation}
Every index \(i\) occurs with \(m_i>0\) on at least one branch.
In the deterministic case all \(m_i>0\). For \(r=1\) every nonempty
branch by itself defines the entire hypersurface.
\end{proposition}
\begin{proof}
The product \(P=\prod_iP_i\) is nonzero, and hence is nonzero somewhere
by Lemma~\ref{l:algebra}(a). A constant accepting branch is impossible.
A nonempty branch accepting at \(F\ne0\) has \(F\ne0\) as a polynomial,
so \(FP\) is nonzero somewhere by the same part of the lemma.
That point would be accepted incorrectly. The remaining nonempty
branches accept at equality with \(F\) nonconstant. By (b) factor \(F\).
For each irreducible factor \(Q\), soundness gives
\(\V(Q)\subseteq\V(F)\subseteq\V(P)\). Part (c) gives \(Q\mid P\),
so unique factorization gives \eqref{eq:branch}. Finally take the
product of the finitely many comparison polynomials. It vanishes
on each \(\V(P_i)\) by completeness. Each \(P_i\) is irreducible,
so (c) and unique factorization place \(P_i\) in at least one comparison.
\end{proof}

\begin{corollary}[Complex witnesses with a single test]\label{c:witness}
On a proper hypersurface, a one-test complex verifier whose only guesses
are field elements gives a deterministic one-test circuit of at most
the same arithmetic cost, allowing a subtraction to form the difference.
\end{corollary}
\begin{proof}
Let \(P\) define the hypersurface, and write \(F(x,z)\) for the
comparison with complex witness tuple \(z\). By Lemma~\ref{l:fixword} the arithmetic subcircuit ending at the comparison is fixed at this length. For acceptance on inequality, a nonzero coefficient
\(a(x)\) of \(F\) as a polynomial in \(z\) gives some \(x\) with
\(P(x)a(x)\ne0\) and then some \(z\) with \(F(x,z)\ne0\), by
Lemma~\ref{l:algebra}(a). This violates soundness. A zero polynomial
on that branch accepts nothing. For acceptance on equality,
a nonzero coefficient of a positive-degree witness monomial similarly
gives \(x\) outside the hypersurface with \(F(x,z)\) nonconstant in
\(z\). Retain one witness coordinate occurring with positive degree
and specialize the others so that its leading coefficient stays
nonzero. Part (a) gives a root in that coordinate, again a contradiction.
Thus \(F\) is independent of \(z\), and \(z=0\) suffices.
\end{proof}

\subsection{Comparing Boolean and complex witnesses at one test}

There is a small but important distinction between the two kinds
of guesses. A complex verifier with only one test cannot in general
spend that test both validating an entire Boolean word and deciding
a separate equation. The following converse simulation exploits
algebraic closure.

\begin{proposition}\label{p:grid}
Under Definition~\ref{d:classes},
\(\Po\subsetneq\No\subseteq\Bo\).
\end{proposition}
\begin{proof}
A complex verifier may ignore its witness. For strictness of the
first inclusion take the problem
\[
           \exists z\in\C\quad xz+y=0 .
\]
It accepts precisely when \(x\ne0\) or \(y=0\). At lengths greater
than two ignore the remaining coordinates. A deterministic test
\(F=0\) would give \(F(x,1)=0\) for all \(x\ne0\), hence also for
\(x=0\) by the root bound. A test \(F\ne0\) would give \(F(0,y)=0\)
for all \(y\ne0\), hence also at \(y=0\). Both conclusions give an
incorrect answer. Padding coordinates can be fixed at zero in either
argument. This example separates the classes by representability
even without an arithmetic size bound.

For the other inclusion fix a complex verifier and a length \(n\).
The comparison is \(F(x,z)\) against zero, with \(r=r(n)\)
witness coordinates and a fixed arithmetic circuit preceding the
test, by Lemma~\ref{l:fixword}. Constant answers require no simulation. Let \(s=s(n)\) be a
polynomial upper bound for the arithmetic cost including formation
of the comparison difference. Each multiplication can at most
double the largest current total degree, so \(\deg_z F\le2^s\).
Consider the integer grid
\[
            \mathcal G=\{0,1,\ldots,2^{s+1}-1\}^r .
\]
Any nonzero polynomial in \(z\) of degree at most \(2^s\) in each
variable has a nonzero value on this grid. Indeed, for one coordinate
this is the root bound, since the integers in the grid are distinct
in characteristic zero. In more coordinates apply induction to a
nonzero coefficient in the last variable, then the univariate bound.
The empty tuple poses no difficulty.

If the verifier accepts at inequality, it suffices to guess
\(z\in\mathcal G\) and test \(F(x,z)\ne0\). If it accepts at
equality, for each fixed \(x\) the exact criterion is
\[
 \big(\exists z\in\C^r\ F(x,z)=0\big)
 \ \Longleftrightarrow\
 F(x,0)=0\ \ \text{or}\ \
 \big(\exists z\in\mathcal G\ F(x,z)\ne F(x,0)\big).
\]
In fact the second alternative says that the polynomial in the
witness is nonconstant, by the grid property applied to the
difference. Such a polynomial has a complex zero by the specialization
argument in Corollary~\ref{c:witness}. For a constant polynomial
the first alternative is the whole criterion.

Each coordinate of a grid point is described by \(s+1\) guessed
bits. Successive doubling and addition form it at polynomial cost.
Every word describes a valid grid point. A separate guessed bit
selects which disjunct to check, so only one comparison is made.
The fixed polynomial time bound and witness length
permit a uniform simulation. This proves \(\No\subseteq\Bo\).
\end{proof}

For a proper hypersurface, Corollary~\ref{c:witness} removes the
complex witness altogether. For the remaining separations, a deterministic equation exists at every admissible length. We must therefore bound its arithmetic cost.

\section{Turning a comparison into a low-degree circuit}\label{s:series}

The defining polynomial may have enormous degree. Two elementary
procedures suffice to retain just the information needed below.

\begin{definition}[Approximation in one degree]\label{d:border}
For a homogeneous polynomial \(f\) of degree \(d\) over \(\C\),
let \(\LP d(f)\) be the least \(s\) for which its coefficient vector
is in the Zariski closure of degree-\(d\) components of size-at-most-\(s\)
circuits in the same variables. The Zariski closure consists of the
common zeros of all polynomial relations satisfied by those vectors.
A coefficientwise complex limit belongs to this closure, since
polynomial equations are continuous. The other degrees of the
circuit outputs are unrestricted.
\end{definition}

\begin{lemma}[Derivative and reciprocal coefficients]\label{l:series}
Let \(F\) be computed by a circuit of size \(s\) on \(n\) coordinates.
For one coordinate \(u\) a joint circuit for \(F\) and \(F_u=\partial_u F\)
has at most \(4s\) gates. Substitute \(x_i=a_i+tL_i(X)\) after taking
this derivative, where the \(a_i\) are scalars, the \(L_i\) are homogeneous
linear forms of total construction cost \(c_L\), and \(F(a)\ne0\).
For any scalar \(\eta\) and integer \(d\ge0\), a division-free circuit
of size
\[
 O\big((s+n+1)(d+1)^2+c_L\big)
\]
computes the degree-\(d\) form \([t^d]\eta F_u/F\) under this substitution.
\end{lemma}
\begin{proof}
Process gates in an order in which the source of each arrow
is processed before its destination. Associate to each original gate
\(v\) two output gates, one for its value \(P_v\) and one for the
derivative \(\partial_uP_v\). For gates of arity zero the derivative
is the constant \(1\) at \(u\) and \(0\) elsewhere. At a sum or
difference gate the same operation on the derivatives suffices.
Suppose the input arrows of a multiplication gate carry \(A,B\).
Keep the original multiplication gate. Add two multiplication gates
for \(A_uB\) and \(AB_u\), and one addition gate receiving their
output arrows. Its value is \(A_uB+AB_u\). This works also when
the two original input arrows have the same source. The transformed
subcircuit ending at \(v\) is constructed once, irrespective of its
fanout. Thus each original arithmetic gate accounts for at most four
arithmetic gates in the new circuit.

After substitution, replace each gate by a subcircuit with
\(d+1\) outputs for the coefficients of \(t^0,\ldots,t^d\).
Addition and subtraction operate on corresponding pairs of coefficients.
For a product, output \(j\) is \(\sum_{i=0}^j A_iB_{j-i}\).
This uses \(j+1\) multiplication gates and \(j\) addition gates.
Summing \(2j+1\) over \(0\le j\le d\) gives \((d+1)^2\) gates. Write \(a'_i=[t^i]F\). Compute the list for \(1/F\)
recursively from
\[
 b_0=1/F(a),\qquad
 b_j=-b_0\sum_{i=1}^j a'_i b_{j-i}\quad(1\le j\le d).
\]
The only inverse here is a complex constant supplied to the circuit,
permitted since \(F(a)\ne0\). The convolution with the derivative list
and multiplication by \(\eta\) finish the calculation. At every
position \(j\), homogeneity of degree \(j\) in \(X\) follows by induction
from the linear substitution and these recurrences.
\end{proof}

\begin{example}[A gate-by-gate calculation]\label{ex:lists}
Take \(A=u+x,\ B=u+y,\ F=AB\). The derivative circuit computes
\(A_u=B_u=1\) and \(F_u=1\cdot B+A\cdot1\).
Set \(u=1,\ x=tp,\ y=tq\), and retain three coefficients per quantity.
With \(v=p+q\) and \(w=pq\), the three output gates of each
coefficient subcircuit give the following values.
\[
\begin{array}{c|rrr}
 \toprule
  & [t^0]&[t^1]&[t^2]\\\midrule
 A&1&p&0\\
 B&1&q&0\\
 F&1&v&w\\
 F_u&2&v&0\\
 1/F&1&-v&v^2-w\\
 F_u/F&2&-v&v^2-2w\\\bottomrule
\end{array}
\]
For example \(b_2=-(v b_1+w b_0)=v^2-w\).
The final entry is \(p^2+q^2\). The mixed term has disappeared even
though the circuit first formed \(pq\). With \(F=A^7B^{11}\) the same
procedure gives \(7p^2+11q^2\), as is also seen directly from
\(F_u/F=7/A+11/B\). Thus a first derivative records large powers without
taking high-order derivatives.
\end{example}

\subsection{Selecting factors by their values at one point}

Write \(x_S=\sum_{i\in S}x_i\), with \(x_\varnothing=0\). Consider
\begin{equation}
 F(u,x)=G(x)\prod_{S\subseteq[m]}(u+x_S)^{r_S},\qquad
 r_S\in\Z_{\ge0},\quad G\ne0 .
 \label{eq:product}
\end{equation}
The product without \(u\) is allowed to be a nonzero constant.
If an exponent is zero, the factor is absent. In the rational
function field the product rule gives
\begin{equation}
 \frac{F_u}{F}=\sum_{S:r_S>0}\frac{r_S}{u+x_S}.
 \label{eq:log}
\end{equation}
This formal identity explains what to compute. In the circuits it
will always be implemented by the coefficient lists of
Lemma~\ref{l:series}.

\begin{lemma}[Selection by a vanishing sum]\label{l:select}
Assume \eqref{eq:product} has a circuit of size \(s\). Fix
\(c=(c_0,c_1,\ldots,c_m)\) with \(G(c_1,\ldots,c_m)\ne0\).
Let \(Z_i\) be variables or zero, \(Z_S=\sum_{i\in S}Z_i\),
and \(c_S=\sum_{i\in S}c_i\). For every \(d\ge1\),
\begin{equation}
 \LP d\left(\sum_{S:c_0+c_S=0} r_S Z_S^d\right)
     \le C(s+m+1)(d+1)^2
 \label{eq:select}
\end{equation}
for an absolute constant \(C\).
\end{lemma}
\begin{proof}
Put \(u=c_0+\tau\) and \(x_i=c_i+\tau t Z_i\). At \(t=0\) the
nonzero value of \(G\) and the finitely many factors
\(c_0+c_S+\tau\) give \(F\ne0\) for all sufficiently small
\(\tau\ne0\). Each \(t\)-coefficient therefore exists as a formal
series coefficient. For a summand of \eqref{eq:log},
\[
 [t^d]\frac{(-1)^d\tau r_S}{c_0+c_S+\tau+\tau t Z_S}
 = r_S Z_S^d\left(\frac{\tau}{c_0+c_S+\tau}\right)^{d+1}.
\]
The factor in parentheses is one for the selected subsets and
tends to zero for all others. For each fixed admissible \(\tau\),
Lemma~\ref{l:series} applies with scalar \(\eta=(-1)^d\tau\),
nonzero constant denominator and linear forms costing \(O(m)\)
gates. The result is homogeneous of degree \(d\), and its limit is
coefficientwise in the same finite set of variables. Definition
\ref{d:border} proves \eqref{eq:select}.
\end{proof}

\section{Encoding a graph in ordinary Nullsack}\label{s:code}

In this section we select subset sums for which knowing the
multiplicities will be unnecessary. We first specify the zero
pattern we want, then explain why it forces large circuits.

Let \(G_{\rm gr}\) be a loopless undirected multigraph on \(d\) vertices
with \(m>0\) edges, numbered \(1,\ldots,m\). Parallel edges have
distinct numbers. For each vertex \(v\), let \(E(v)\) be its incident
edges. Choose an integer \(q\ge2\). At \(v\) form a table with one
variable \(X_{v,\alpha}\) per assignment
\(\alpha:E(v)\to[q]\). A vertex of degree zero has a single entry.

\begin{definition}[The coefficient array]\label{d:array}
For a polynomial \(f\) in the table variables let
\[
 \slot(f)_{(\alpha_v)_v}
  =\left[\prod_v X_{v,\alpha_v}\right]f .
\]
This array records just the coefficients using one entry from every
table. A tuple is \emph{consistent} if the two entries selected at
the ends of each edge assign it the same label. Equivalently, for
some \(g\in[q]^m\) one has \(\alpha_v=g_v:=g|_{E(v)}\) at every \(v\).
\end{definition}

\begin{lemma}[Simultaneous vanishing]\label{l:center}
Suppose \(n\ge1+\sum_v q^{|E(v)|}\). Name one coordinate \(u\),
use one \(x_{v,\alpha}\) for each table entry, and call unused
coordinates padding. There is a point in \(\C^n\) whose vanishing
nonempty subset sums are precisely
\[
 h_g=u+\sum_v x_{v,g_v}\qquad(g\in[q]^m).
\]
\end{lemma}
\begin{proof}
Orient each edge and set \(\sigma_{vj}=1\) at its tail and \(-1\)
at its head. Use one distinct power of a positive integer \(B>2nq+2\)
for each of the symbols \(\lambda_v,\theta_j,\xi_i\), indexed by
vertices, edges and padding coordinates. Use nonnegative exponents.
Set
\[
 c_0=-\sum_v\lambda_v,\qquad
 c_{v,\alpha}=\lambda_v+\sum_{j\in E(v)}
            \sigma_{vj}\alpha(j)\theta_j,\qquad
 c_i=\xi_i\quad\text{on padding}.
\]
Every coefficient of a power of \(B\) in a subset sum has absolute
value at most \(nq+1<B\). Reduction modulo \(B\), followed by
division by \(B\) and repetition, shows that a zero sum has every
coefficient zero. Thus it uses no padding. Its count in each table
is the indicator of including \(u\), by the coefficients of the
\(\lambda_v\). Nonemptiness forces \(u\) and one entry per vertex.
The coefficients of the \(\theta_j\) require equality of the two
labels on each edge. Conversely any such choice sums to zero.
\end{proof}

\begin{proposition}[The array forced by the decision problem]\label{p:forced}
Let \(F\) have size \(s\) and vanish exactly on Nullsack in \(n\)
variables. Under the dimension condition of Lemma~\ref{l:center}
there is a degree-\(d\) form \(f\) with
\[
 \LP d(f)\le C(s+n+1)(d+1)^2,\qquad
 \slot(f)_{(\alpha_v)_v}=
 \begin{cases}
  d!\,r_g & \alpha_v=g_v\text{ for every }v,\\
  0 & \text{otherwise},
 \end{cases}
\]
where each \(r_g\) is a positive integer.
\end{proposition}
\begin{proof}
All nonempty subset sums are nonconstant irreducible linear forms.
Two distinct subsets give different lists of variables with coefficient one, so no two of the forms are scalar multiples. The single
comparison \(F=0\) defines precisely their union, so
Proposition~\ref{p:path} gives \eqref{eq:product} with every
\(r_S>0\) for subsets of the remaining \(n-1\) coordinates.
Here \(G\) is the scalar times the factors omitting \(u\).
None vanishes at the point of Lemma~\ref{l:center}. Apply
Lemma~\ref{l:select} at that point, with \(Z_i=X_{v,\alpha}\)
for each table position and zero on padding. The surviving form is
\[
 f=\sum_{g\in[q]^m}r_g\left(\sum_v X_{v,g_v}\right)^d.
\]
Only one monomial in each power uses all tables, with coefficient
\(d!\). Different \(g\)'s give different tuples. Characteristic zero
makes \(d!r_g\ne0\) for each \(g\).
\end{proof}

\begin{example}[One edge and two labels]\label{ex:edge}
Take a single edge from \(v\) to \(w\). With the coordinates in
the order \(u,x_{v,1},x_{v,2},x_{w,1},x_{w,2}\), one may use
\[
                  c=(-11,101,201,-90,-190).
\]
The positive subset sums of \(101,201\) are \(101,201,302\).
The only matches among subset sums of \(11,90,190\) are
\(101=11+90\) and \(201=11+190\). Thus precisely the two indicated
triples vanish. For powers \(7,11\) the selected form is
\(7(X_{v,1}+X_{w,1})^2+11(X_{v,2}+X_{w,2})^2\).
Its array is \(\operatorname{diag}(14,22)\). The other squares in
the expansion play no role. We next show why the two unequal entries
carry as much information for the lower bound as two entries equal to one.
\end{example}

\section{Why nonzero weights suffice}\label{s:price}
A tensor here is a finite coefficient array over \(\C\), viewed
as a vector in the tensor product of its index spaces in their given
bases. Place each index at a point of
a finite-dimensional real Euclidean space, combining indices placed at
one point into one tensor factor. A local map is an arbitrary linear
map on that whole factor. It may add, contract or mix indices there.
The tensor product of arrays multiplies their entries and keeps both
lists of indices. If sites coincide, we group the resulting indices
at those sites. The \emph{format} specifies the dimensions of the index spaces at each site. A \emph{contraction} applies a linear functional to selected indices, leaving the other indices unchanged. An equality tensor of dimension \(q\) on two
sites is \(\sum_{i=1}^q e_i\otimes e_i\). Its version on \(S\) is
\(\Delta_S(q)=\sum_{i=1}^q\bigotimes_{u\in S}e_i\).

\begin{theorem}[Euclidean tensor prices]\label{t:price}
Following \cite[Theorem 3.1]{paths} and \cite[Theorem 1.1]{geo}, fix a
finite-dimensional Euclidean space and an algebraically closed
coefficient field. There is one compatible real price \(H\) on all
nonzero finite placed tensors, with \(H(0)=-\infty\). Adding unused
sites does not change it. The following properties hold.
\begin{enumerate}[label=\arabic*.]
\item Tensor product adds prices. Local linear maps cannot increase
price.
\item \(H(\Delta_S(q))=W(S)\log q\) for every nonempty finite \(S\)
and integer \(q\ge1\), where
\(W(S)=\sqrt{2\pi}\,\mathbb E\max_{u\in S}\langle g,u\rangle\)
and \(g\) is a standard Gaussian vector. For two sites \(W\) equals their distance.
\item For \(L\ge1\) arrays in the same format on the same sites \(S\),
\(H(\sum_i T_i)\le\max_i H(T_i)+W(S)\log L\).
\item For a fixed format and placement each sublevel
\(\{T:H(T)\le a\}\) is Zariski closed.
\end{enumerate}
\end{theorem}

We use this result only for \(\C\), algebraically closed, and
\(\mathbb R^m\) with \(m\) a finite number of edges. All formats and
auxiliary sets of sites are finite. A local tensor can be supplied from
a scalar at zero price, since a singleton has width zero and the scalar is the case \(q=1\) of part 2. To move an index from a site \(u\) to another site \(v\),
take a tensor product with an equality tensor on \(\{u,v\}\).
Contract the original index with the new index at \(u\), retaining
the new one at \(v\). The price increases by at most the distance
between the sites times the binary logarithm of the index dimension.

For example, suppose an array is \(\sum_i e_i\otimes T_i\), with
the \(q\)-dimensional index \(i\) at \(u\). Multiply it by
\(\sum_j e_j\otimes e_j\) on \(u,v\). At \(u\) apply the functional
that sends \(e_i\otimes e_j\) to \(1\) if \(i=j\) and to \(0\)
otherwise. The result is \(\sum_i e_i\otimes T_i\) with the displayed
index now at \(v\). The old and new array have the same entries.
Parts 1 and 2 apply to the tensor product of the original array
and this two-site tensor, followed by the single local map. They
bound the price increase by \(\|u-v\|\log q\). When the sites
coincide no operation is needed.

\begin{lemma}[Copying a common index to the midpoint]\label{l:copy}
For a finite complex tensor with sites in the fixed Euclidean space, suppose two distinct sites carry \(q\)-valued indices which agree
on every nonzero entry of a tensor \(T\). Appending a copy of that
common label at their midpoint has no price cost, even if the midpoint
already carries other indices.
\end{lemma}
This is the midpoint case of the argument of
\cite[Proposition 5.2]{geo}. We derive it directly from the four
properties of Theorem~\ref{t:price} so that one and the same function
\(H\) is used for all auxiliary tensors.

\begin{proof}
Call the sites \(u,v\), their midpoint \(z\), and their distance \(D\).
All auxiliary labels and index spaces below are finite, and all
linear maps use complex scalars on the grouped factors of this same
Euclidean placement. Write labels from \(0\) to \(q-1\). With the old common label \(h\),
append indices \(i,j,g\) at \(u,v,z\), respectively.
Impose \(g=h+j-i\) by extracting the coefficient of
\(t^{2(q-1)}\) in the product of the three local monomials
\[
    t^{q-1-h+i},\qquad t^{q-1-j},\qquad t^g .
\]
This polynomial has degree at most \(4(q-1)\).
Interpolation at \(L=4(q-1)+1\) distinct complex points is implemented
using the invertible evaluation matrix on polynomials of degree below \(L\), since Lemma~\ref{l:algebra}(a) excludes \(L\) distinct roots for such a nonzero polynomial. Realize the interpolation by tensoring with \(\Delta_{\{u,v,z\}}(L)\). Its shared index selects
the evaluation at all three sites, with the interpolation weight at one
site. These are local maps, including when there are old indices at
\(z\), on which we use the identity. Parts 1 and 2 of Theorem~\ref{t:price} give an additional cost at most \(D\log L\)
because the midpoint leaves the convex hull unchanged.

On every remaining nonzero entry, \((g-h)^2=g^2-h^2-2hj+2hi\) is a sum
of local exponents. Indeed \(g-h=j-i\), and the terms \(-h^2+2hi\), \(-2hj\)
and \(g^2\) can be assigned to \(u,v,z\), respectively.
Both endpoints carry \(h\). Scaling the bases by
the corresponding powers of a nonzero parameter and taking its limit
to zero retains precisely \(g=h\), hence \(j=i\). Negative local exponents are harmless at a nonzero parameter.
The exponent of every surviving coordinate is nonnegative, so the
limit exists. Part 1 applies to the diagonal local maps at each
nonzero parameter. Part 4 passes the bound to the limit because
the placement and format are fixed and polynomial equations are
continuous.
The result is the desired copied tensor \(T'\) tensored with an independent
equality tensor on \(u,v\). Parts 1 and 2 apply to this tensor product and the two sites at distance \(D\). Consequently
\[
     H(T')+D\log q\le H(T)+D\log(4q-3).
\]
Use the same argument on the tensor power of order \(a\), grouping the
labels into one \(q^a\)-valued label. The copied tensor is then
\((T')^{\otimes a}\) up to local relabeling. Both relabelings are local inverses. Part 1 applied to these finite
powers and \(4q^a-3\le4q^a\) give
\(H(T')-H(T)\le 2D/a\) for nonzero \(T\). Let \(a\) tend to infinity.
The zero case is immediate.
\end{proof}

\subsection{Application to the coefficient array}
For the graph of Section~\ref{s:code}, split each table index into
its individual incident edge labels in the given basis. Place the
two indices of edge \(j\) at the opposite unit vectors
\(\pm e_j\) in \(\R^m\), assigning the signs once and for all.
There are \(2m\) endpoint indices, each of dimension \(q\).
A table at an isolated vertex has a one-dimensional index which
may be omitted.

\begin{lemma}[Independence of the weights]\label{l:weight}
Suppose an array \(T\) is zero off the consistent tuples and has
value \(a_g\ne0\) at every consistent tuple \(g\in[q]^m\).
In the specified placement its price is \(2m\log q\).
\end{lemma}
\begin{proof}
For the upper bound supply the finite complex array at the origin
and deliver each of its \(2m\) indices distance one. The local
contractions and the two-site equality tensors satisfy parts 1
and 2 of Theorem~\ref{t:price}, with dimension \(q\) on each pair.
For the lower bound copy the label on each edge to the origin by
the midpoint lemma. Its two distinct sites carry identical labels
on every nonzero entry by consistency. Earlier copies leave these
agreements unchanged. Once all copies are present, apply at this one
site the complex linear functional defined on its entire basis by
\[
           e_{g_1}\otimes\cdots\otimes e_{g_m}\longmapsto 1/a_g .
\]
This is defined for all \(q^m\) basis vectors. It is local even
when \(a_g\) depends on the entire labeling. The resulting array is
the tensor product of \(m\) equality tensors on the opposite pairs.
Part 1 permits the local map and adds the prices of these finite
tensors. Part 2 gives \(2\log q\) for each pair of sites at distance
two. This proves the matching lower bound.
\end{proof}

The functional in this proof need not have a small arithmetic
circuit. Theorem~\ref{t:price} permits every linear map at a single
site. This is precisely where a lower bound for weighted arrays
avoids an algorithm for finding the individual multiplicities.

\section{A lower bound for the graph array}\label{s:cut}

The following proof adapts the method of \cite[\S\S3--4]{paths}.
We give the construction and estimates since the graph and its
parameters determine the quantitative bound for Nullsack.

\begin{lemma}\label{l:graph}
For every sufficiently large \(d\) there is a loopless multigraph
on \(d\) vertices of maximum degree at most \(16\), with at most
\(8d\) edges, in which every vertex cut with both sides of size
at least \(d/3\) crosses at least \(b=d/48\) edges.
\end{lemma}
\begin{proof}
For a set \(U\) of vertices the cut is the partition into \(U\)
and its complement. An edge crosses it if its ends are on opposite
sides. Take eight independent uniformly random permutations of the vertices.
Include one undirected edge for each arrow \(i\mapsto\pi(i)\), keeping
parallel edges and discarding loops. The degree and edge bounds follow.
For a fixed set of size \(j\in[d/3,d/2]\), fewer than \(j/16\) arrows
leaving it under one permutation implies that some specified subset
of \(j-\ell\) elements stays inside, for \(\ell=\lfloor j/16\rfloor\).
A union bound over the choices gives probability at most
\[
  \binom j\ell (j/d)^{j-\ell}
       \le (16\mathrm e)^{j/16}2^{-15j/16}
       \le 2^{-9j/16}.
\]
Indeed sampling without replacement only decreases the successive
probabilities of staying in the set, and \(\binom j\ell\le16^\ell(1+1/16)^j\).
A cut with fewer than \(j/16\) edges requires this event for all eight
permutations, of probability at most \(2^{-9j/2}\le 2^{-3d/2}\).
There are at most \(2^d\) choices of the smaller side, so the probability of some failure is at most
\(2^{-d/2}<1\). Whenever all these events are avoided, each relevant
cut crosses at least \(j/16\ge d/48\) edges.
\end{proof}

\lead{Parameters}
For integer \(q\) sufficiently large take such a graph with
\[
 w=\log q,\qquad
 d=\left\lfloor\frac{2^{-20}w}{\sqrt{\log(2w)}}\right\rfloor,\quad
 b=d/48,\qquad m=|E(G_{\rm gr})|\le 8d .
\]
The small absolute constant makes the estimates explicit. All size assertions concern sufficiently large parameters.

\begin{theorem}\label{t:array}
Let \(f\) be a degree-\(d\) form in these tables. Suppose
\(\slot(f)\) is zero on inconsistent tuples and nonzero on
every consistent tuple. If \(\LP d(f)\le s\), then for some
absolute constant \(C_0\),
\begin{equation}
 \log\big(C_0(s+1)(d+1)^2\big)\ \ge\ w\sqrt b/2 .
 \label{eq:graphbound}
\end{equation}
There is no constraint on the other coefficients of \(f\).
\end{theorem}
\begin{proof}
\emph{Decomposing a circuit.}
First consider the degree-\(d\) component of a size-\(s\)
circuit. Replace each arithmetic gate by a subcircuit computing
homogeneous components up to degree \(d\). This uses the same
convolution as Lemma~\ref{l:series}, with the total degree taking
the place of the exponent of \(t\), and costs \(O((d+1)^2)\)
gates per original gate. At most \(2s+1\) gates of arity zero
are needed since each used one supplies at least one of the
\(2s\) input arrows or is itself the designated output.
Each homogeneous gate has an assigned degree, even if its value
is zero. At a product gate the two degrees add. At a sum or
difference gate they coincide.

Write the degree-\(d\) component as a sum of terms \(Q_vP_v\),
where \(P_v\) is the polynomial computed by gate \(v\) and
\(Q_v\) is homogeneous of degree \(d-\deg P_v\). Start with the
designated gate of degree \(d\) and multiplier \(1\). Process
the gates in reverse order, visiting a gate after every gate
that uses it. Add all multipliers arriving at the same gate
before processing that gate. This is where the fanout matters.
Discard any term with an identically zero factor. The argument
only asserts existence of a decomposition.

Keep the term at \(v\) unchanged if the degree at \(v\) is at
most \(2d/3\). Above that threshold, distribute \(Q_v\) through
an addition or subtraction. For a multiplication gate, denote
the sources of the two input arrows by \(a,b\), ordered so that
\(\deg P_a\ge\deg P_b\). Replace the term by
\((Q_vP_b)P_a\), sending \(Q_vP_b\) to \(a\). This uses just one
term also for \(a=b\). The degree at \(a\) is greater than
\(d/3\), since it is at least half the degree at \(v\).
Thus the final terms have \(d/3<\deg P_v\le2d/3\). Each gate
contributes at most one final term. There are at most
\(R=C_0(s+1)(d+1)^2\) terms.

\emph{Grouping the coefficients.}
In a monomial using one entry per table, each retained \(P_v\) uses a subset \(U\) of the
tables and its multiplier uses the complement. For fixed \(U\)
the coefficient from this assignment is the product of the
coefficient in \(P_v\) on \(U\) and that in \(Q_v\) on the complement.
In matrix form, using the labels of \(U\) as row indices and the
others as column indices, this gives at most rank one. Group by \(U\). If a group occurs, then \(d/3<|U|\le 2d/3\) because each retained polynomial is homogeneous of that degree. The complement thus has size at least \(d/3\) as well. There are at most \(2^d\)
arrays, each of rank at most \(R\) across its own cut, and each cut
crosses at least \(b\) edges. This argument specializes the decomposition method of
\cite[Lemma 4.2]{paths} and proves it here for our parameters.

\emph{The cost of one group.}
Fix a nonzero group. Let \(a\) be the sum of the endpoint vectors
on the \(U\) side.
Internal edges cancel and crossing edges give distinct orthogonal
unit vectors, so \(\|a\|\ge\sqrt b\). Supply a rank factorization
of the array by sending a shared \(R\)-valued index between the origin
and \(z=\lambda a/\|a\|\). At those two sites apply the two local
maps giving the factors, with side \(U\) supplied at \(z\). A rank-at-most-\(R\) matrix is a sum of at most \(R\) outer products by expanding its columns in a basis. Pad with zeros if necessary. Thus the maps just described are linear maps on the full factors of that common label. Deliver
all endpoint indices to their assigned sites. For a unit endpoint \(u\),
\(\|u-z\|\le1-\langle u,z\rangle+\lambda^2/2\).
This follows by applying
\(\sqrt{1+x}\le1+x/2\) at \(x=\lambda^2-2\langle u,z\rangle\ge-1\).
The \(U\)-side linear terms sum to \(-\lambda\|a\|\), while the other
side starts at the origin. Parts 1 and 2 of Theorem~\ref{t:price}
apply in the finite-dimensional space \(\R^m\) to the complex rank decomposition,
one pair of sites at distance \(\lambda\) with an \(R\)-valued label,
and the \(2m\) deliveries of \(q\)-valued indices. All contractions
are within sites. This gives the upper bound
\[
 2mw-\lambda(w\sqrt b-\log R)+mw\lambda^2 .
\]
If \(\log R<w\sqrt b/2\), choose \(\lambda=\sqrt b/(4m)\).
The saving is at least \(wb/(16m)\ge w/6144\).

\emph{Adding the groups and taking limits.}
The auxiliary indices are now contracted. All at most \(2^d\) summands have the same \(2m\) endpoint sites and the same dimensions, so part 3 of Theorem~\ref{t:price} applies. The price penalty for
their sum is at most \(d\sqrt{4\pi\ln(2m)}<w/12288\) for large \(w\).
Indeed bounding the exponential of the maximum of \(2m\) standard
normal coordinates by the sum of exponentials gives
\[
  \mathbb E\max_{u}\langle g,u\rangle
   \le \frac{\ln(2m)}{t}+\frac{t}{2}\quad(t>0)
\]
by convexity and the normal integral
\(\mathbb E\exp(t\langle g,u\rangle)=\exp(t^2/2)\)
for each unit vector, obtained by completing the square.
Choose \(t=\sqrt{2\ln(2m)}\).
For large \(w\) one has \(2m\le16d\le (2w)^2\).
Consequently
\[
 d\sqrt{4\pi\ln(2m)}
 \le 2^{-20}w\sqrt{8\pi\ln 2}<w/12288 .
\]
Thus every size-\(s\) circuit under the assumed strict bound on
\(\log R\) gives price at most \(2mw-w/12288\), including the zero
array. This single bound is independent of the chosen circuit.
Part 4 applies because the complex coefficient array has fixed
dimensions and placement for this \(d,q,G_{\rm gr}\). The inverse
image of its closed sublevel under the linear coefficient map
\(\slot\) is closed. It therefore includes every degree-\(d\)
form with \(\LP d(f)\le s\). This contradicts Lemma~\ref{l:weight}.
\end{proof}

\subsection{Consequences for Nullsack and Knapsack}

\begin{theorem}[Uniformity in the multiplicities]\label{t:null}
For all sufficiently large \(n\), any complex circuit computing
\[
 c\prod_{\varnothing\ne S\subseteq[n]}x_S^{r_S}
 \qquad(c\ne0,\quad r_S\in\Z_{>0})
\]
has size \(2^{\Omega(\rate(n))}\). The same estimate holds for
\(c\prod_{\varnothing\ne S\subseteq[n]}(a-x_S)^{r_S}\), with or
without an extra positive power of \(a\). The implicit constant
is independent of the exponents and the nonzero scalar.
\end{theorem}
\begin{proof}
Choose \(q=\lfloor n^{1/17}\rfloor\) and the graph above. For large
\(n\), \(d\) is sufficiently large for Lemma~\ref{l:graph} and
\(1+dq^{16}\le n\), since \(d=O(\log n)\). The degree bound at
the vertices gives enough coordinates for Lemma~\ref{l:center}.
For Nullsack, all powers are positive and \(c\ne0\), so the zero set
is exact. Proposition~\ref{p:forced} gives a degree-\(d\) form whose array
is nonzero on every consistent tuple and zero on every other tuple.
Its degree-\(d\) approximation size is at most
\(C(s+n+1)(d+1)^2\) for original size \(s\).
For Knapsack set \(u=a\) and negate the \(n\) other coordinates,
at cost at most \(n\). Now \(G\) in \eqref{eq:product} is constant.
Use the same construction with \(n+1\) available positions. Each
selected subset contains \(d\) table entries besides \(u\), so its
power is positive in either convention for the empty subset.
Also \(c_0=-\sum_v\lambda_v\ne0\), so \(u\) alone is never selected.
Lemma~\ref{l:select} and the coefficient calculation in
Proposition~\ref{p:forced} give the very same array conditions.

Thus Theorem~\ref{t:array} applies in both cases. It gives
\[
 C'(s+n+1)(d+1)^4\ \ge\ 2^{w\sqrt b/2}.
\]
Here \(w=\Theta(\log n)\) and
\(b=\Theta(\log n/\sqrt{\log\log n})\), whence
\(w\sqrt b=\Theta(\rate(n))\). Since \(\rate(n)/\log n\to\infty\),
the polynomial factors and the additive \(n+1\) can be absorbed
by decreasing the positive constant in the exponent.
\end{proof}

\begin{corollary}\label{c:null}
Nullsack and Knapsack belong to \(\Bo\setminus\Po\).
\end{corollary}
\begin{proof}
For bits \(b_i\) let \(p=\prod_i(1-b_i)\). Check just
\[
                \sum_i b_i x_i-a+(a+1)p=0.
\]
At the all-zero word the left side is \(1\), and otherwise it
is the chosen sum minus \(a\). Take \(a=0\) for Nullsack.
This costs \(O(n)\) operations and one test. If the empty subset
is allowed for Knapsack, drop the last term.
For a deterministic solution, the linear forms are irreducible.
Two Nullsack subsets differ in at least one variable that occurs
in just one of the two forms. Two Knapsack forms have coefficient
one at \(a\) and differ in at least one other coefficient. Thus
no two distinct forms in either list are scalar multiples. The origin belongs to
each yes set, and data \(x_i=1\), with \(a=-1\) when present, lie
outside. Proposition~\ref{p:path} forces positive powers of exactly
the required factors. Forming a difference costs at most one gate,
so Theorem~\ref{t:null} proves the assertion. Replacing \(n\) by
the Knapsack length \(n+1\) preserves the order of the estimate.
\end{proof}

\begin{corollary}[Selecting exactly half the positions]\label{c:half}
For lists of length \(2j\), the problem of whether exactly \(j\)
positions sum to zero belongs to \(\Bo\setminus\Po\).
Its deterministic one-test cost is \(2^{\Omega(\rate(2j))}\).
\end{corollary}
\begin{proof}
A Boolean guess specifies the positions. Discrete control may count
the selected bits and reject a wrong cardinality without testing
field elements. The only field test checks the sum.
For the lower bound choose \(q=\lfloor j^{1/17}\rfloor\) and
the associated graph used in Theorem~\ref{t:null}.
For large \(j\), \(1+dq^{16}\le j\) and \(d+1\le j\).
Besides \(u\) and the tables use \(j-d-1\) additional mandatory
positions. There is room in the \(2j\) coordinates.
In Lemma~\ref{l:center} give each such position its own unused
power of the base \(B>4jq+2\), and subtract the sum of those powers
from \(c_0\). The same digit argument forces each such position
to occur exactly when \(u\) occurs. All the vanishing nonempty
subsets therefore have size \(1+d+(j-d-1)=j\).

The defining forms for this problem are distinct nonassociate
linear polynomials. Proposition~\ref{p:path} forces a positive
power on each of them in a deterministic comparison. The factors
omitting \(u\) are nonzero at the specified point. In
Lemma~\ref{l:select} use zero perturbations on the mandatory
positions and the padding. The surviving form and its nonzero
consistent array are exactly as in Proposition~\ref{p:forced}.
The graph has the same degree, cut and size conditions as before,
so Theorem~\ref{t:array} gives the claimed cost with
\(\log q=\Theta(\log(2j))\).
\end{proof}

\section{When a family of powers is constant}\label{s:per}

For a \(k\times k\) matrix \(X\) of independent indeterminates write
\[
 \Per_k(X)=\sum_{\pi\in\Sym_k}\prod_{i=1}^kX_{i,\pi(i)},\qquad
 \HC_k(X)=\sum_{\substack{\pi\in\Sym_k\\\pi\text{ is a single cycle}}}
                 \prod_{i=1}^kX_{i,\pi(i)}.
\]
We give the quantitative theorem and the precise way in which we
apply it. The notation \(\underline L_F^{[k]}\) extends
Definition~\ref{d:border} to a field \(F\) by using the coefficient
image over its algebraic closure and geometric Zariski closure.
The operations are binary \(+,-,\times\) with free variables and scalars,
and there is no restriction on depth or intermediate degrees.

\begin{theorem}[OpenAI {\cite[Theorem~1.1, pp.~1--2]{OAI}}]\label{t:per}
There is an absolute \(b>0\) such that, for every characteristic
\(p\) (zero or prime), there is an \(N_0(p)\) with the following
property. For every field \(F\) of characteristic \(p\) and every
integer \(N\ge N_0(p)\),
\[
 \underline L_F^{[N]}(\HC_N)\ \ge\
      \exp\!\left(b\,\frac{(\ln N)^2}{(\ln\ln N)^2}\right).
\]
If \(p\ne2\), the same inequality holds for
\(\underline L_F^{[N]}(\Per_N)\).
\end{theorem}

We use the written approximation theorem. The accompanying account
of formal verification \cite{Scope} distinguishes the exact
superpolynomial assertion from this quantitative approximation bound.

\begin{lemma}[Conversion to problem length]\label{l:rate}
Let \(s\) be a circuit cost at length \(n\), and suppose
\(n^\delta\le k\le n^A\) for fixed \(\delta,A>0\) and large admissible
\(n\). Suppose in the \(k^2\) independent matrix variables that
\(\Per_k\) is computed exactly, or is a coefficientwise limit of
degree-\(k\) homogeneous polynomials, by division-free complex circuits
of size at most \(C(s+1)^a n^b\) for fixed \(C,a,b>0\).
Then \(s\ge 2^{\Omega(\strong(n))}\).
\end{lemma}
\begin{proof}
The field is \(\C\), algebraically closed of characteristic zero, so
the permanent clause of Theorem~\ref{t:per} applies. The order
\(k\ge n^\delta\) eventually reaches \(N_0(0)\). The variables are
independent and the target has degree \(k\). An exact circuit gives
its own degree-\(k\) component. In the limit case the degree and
coordinates are fixed at each length, so Definition~\ref{d:border}
places the target in the required closure. The allowed gates and free
scalars agree exactly with the theorem. Thus the stated size upper
bound is at least \(2^{\Omega(\strong(k))}\). The two bounds on \(k\)
give \(\strong(k)=\Theta(\strong(n))\). Taking logarithms absorbs
\(\log C+b\log n\), proving the claim.
\end{proof}

\subsection{The squarefree result and the generalization needed here}

For comparison we state the corresponding construction theorem
for the original products. Write \(L_D(P)\) for the least size
computing the formal polynomial \(P\) exactly with scalars from a
commutative integral domain \(D\) with identity. Let
\[
        K_n(x,a)=\prod_{\varnothing\ne S\subseteq[n]}(a-x_S).
\]
Separating the factors containing the last coordinate from the others
gives the identity
\[
 N_{n+1}(-x_1,\ldots,-x_n,a)
   =(-1)^{2^n-1}N_n(x)\,a\,K_n(x,a).
\]
In particular the extra zero sets would affect a decision reduction.

\begin{theorem}[Prunescu {\cite[Theorem 1.1 and Corollary 1.2]{Pru}}]\label{t:pru}
For \(n\ge2\) and \(k=\lfloor\sqrt{n-1}\rfloor\), an absolute
constant \(C\) satisfies
\[
 \LP k(\Per_k)\le C(k+1)^3\big(L_{\C}(N_n)+n+1\big).
\]
There is a division-free circuit of this size over \(\C(\varepsilon)\)
whose output is homogeneous of degree \(k\), with coefficients
regular at zero specializing to \(\Per_k\). There are absolute
constants \(c>0,n_0\) such that every characteristic-zero
integral domain \(D\) with identity and all \(n\ge n_0\) satisfy
\[
 \min\{L_D(N_n),L_D(K_n)\}\ge
 \exp\left(c\,\frac{(\ln n)^2}{(\ln\ln n)^2}\right).
\]
\end{theorem}

The construction below gives the needed generalization directly.
In particular its proof does not assume that a circuit for a power
can be converted into a circuit for its squarefree part.

\begin{lemma}[A common exponent on one cardinality]\label{l:layer}
Suppose a size-\(s\) circuit computes \eqref{eq:product} on \(u,x_1,\ldots,x_m\).
Suppose \(G\) is a nonzero constant times a product of nonempty
subset sums of \(x\), repetitions allowed, including the empty
product. For integers \(k\ge2,\ \ell\ge k,\ m\ge k^2+\ell-k\),
assume that \(r_S=r>0\) for all subsets of cardinality \(\ell\).
There is no other condition on the nonnegative exponents. Then
\[
             \LP k(\Per_k)\le C(s+m+1)(k+1)^3 .
\]
The approximating circuits have homogeneous degree-\(k\) outputs.
\end{lemma}
\begin{proof}
We adapt the selection and truncated-series construction of
\cite[\S\S2--5]{Pru}. We include the details since the other
cardinalities may be absent, and a branch need only contain one
specified cardinality.

\emph{Choosing the subsets.}
Use \(k^2\) positions for the cells \((i,j)\) of the matrix,
\(\ell-k\) further positions that must all be selected, and the
remaining positions as padding. Put \(B=k+1\) and
\[
 a_{ij}=B^{i-1}+B^{k+j-1},\qquad
 A=\sum_{h=0}^{k+\ell-1}B^h .
\]
Give the required further positions the distinct weights
\(B^{2k},\ldots,B^{k+\ell-1}\), an empty list if \(\ell=k\).
Padding positions each have weight \(A+1\). Write \(a(S)\) for
the sum of the weights at positions of \(S\).
No padding can occur if \(a(S)=A\). In the remaining positions
each row and column digit is at most \(k<B\), and each other
digit is at most one. There is no carry. Equality with \(A\)
therefore means one cell per row and column and every required
further position. These subsets have cardinality \(\ell\) and
are indexed by permutations. In particular their exponent is \(r\).

\emph{Obtaining products of different entries.}
A power of a sum also contains repeated entries. To retain just
the product of the \(k\) selected matrix entries, work modulo
\(t^{k+1}\) and put
\[
 L_{ij}=\sum_{\nu=1}^k
              \frac{(-1)^{\nu+1}}{\nu}t^\nu X_{ij}^{\nu},
 \qquad L_e=0\text{ at all other positions},\qquad
 L_S=\sum_{e\in S}L_e .
\]
These are the first terms of the series for \(\ln(1+tX_{ij})\),
understood purely formally. For each integer \(0\le\lambda\le k\)
form the derivative \(F_u\) first, then substitute
\[
 u=-A+\tau,\qquad x_e=a_e-\tau\lambda L_e .
\]
At \(t=0\) every \(x_e=a_e>0\), so the prescribed \(G\) is
nonzero. Each other factor has constant term \(a(S)-A+\tau\),
nonzero for \(0<|\tau|<1\) since \(a(S)-A\) is an integer.
Consequently \eqref{eq:log} and a finite geometric expansion give
\[
 H_\lambda=\tau\,\frac{F_u}{F}
  =\sum_{S\subseteq[m]} r_S\sum_{j=0}^k
       \rho_S^{\,j+1}\lambda^j L_S^j\pmod{t^{k+1}},
 \qquad \rho_S=\frac{\tau}{a(S)-A+\tau}.
\]
Indeed \(L_S\) has zero constant term. At \(\tau\to0\) precisely
the selected subsets have \(\rho_S\to1\), and all others have
\(\rho_S\to0\).

Choose scalars \(w_\lambda\) solving
\(\sum_{\lambda=0}^k w_\lambda\lambda^j=1/j!\) for \(0\le j\le k\),
with zeroth powers equal to one. The evaluation matrix on
\(0,\ldots,k\) is invertible since a degree-at-most-\(k\) polynomial
with \(k+1\) distinct roots is zero. Its transpose is invertible
as well. Hence, writing \(D(U)=\sum_{j=0}^k U^j/j!\), we have
\begin{equation}
 \lim_{\tau\to0}\frac1r\sum_{\lambda=0}^k
               w_\lambda[t^k]H_\lambda
       =\sum_{S:a(S)=A}[t^k]D(L_S).
 \label{eq:perlimit}
\end{equation}
All scalar divisions here are by nonzero complex constants.

For \(U\) divisible by \(t\), put \(D(U)=\sum_{j=0}^k U^j/j!\).
Expanding each power by the binomial formula gives
\(D(U+V)=D(U)D(V)\) modulo \(t^{k+1}\) for \(U,V\) divisible by \(t\).
For \(L=L_{ij}\) and \(x=X_{ij}\), direct differentiation of the
truncated polynomials gives
\((1+tx)L'=x\) and \((D(L))'=D(L)L'\) modulo \(t^k\).
Consequently \(Y=D(L)\) has \(Y(0)=1\) and
\((1+tx)Y'=xY\bmod t^k\). Writing \(Y=\sum a_jt^j\) gives
\((j+1)a_{j+1}=(1-j)xa_j\) for \(0\le j<k\).
Thus \(Y=1+tx\). Each selected subset contributes the product of its \(k\) matrix
entries, since the extra positions have zero \(L_e\).
This identifies \eqref{eq:perlimit} with the ordinary permanent.

\emph{Gate count.}
No enumeration of subsets occurs in the circuit. At each fixed
\(\tau\) generate the powers through order \(k\) for all \(k^2\)
cells by successive multiplications, in \(O(k^3)\) gates.
For each of the \(k+1\) interpolation values of \(\lambda\), form the substituted coefficient lists
and propagate value and derivative lists through the circuit as
in Lemma~\ref{l:series}. The substitution here is polynomial in
\(t\). The same convolution proof applies since each position
\(j\) starts homogeneous of degree \(j\) and the denominator at
zero is a nonzero scalar as checked above. This costs
\(O((s+m+1)(k+1)^2)\) gates per interpolation value, including the reciprocal
recursion. Add the weighted final coefficients and scale by \(1/r\).
The result has degree \(k\) in the \(k^2\) independent variables.
Definition~\ref{d:border} applies to the coefficientwise limit
\eqref{eq:perlimit}, with the asserted size bound.
\end{proof}

\begin{example}[Two rows, including the interpolation]\label{ex:matching}
Take \(m=5,\ k=\ell=2\). The four cell weights in row order are
\(10,28,12,30\), the padding weight is \(41\), and \(A=40\).
The selected pairs are \(\{1,4\}\) and \(\{2,3\}\). For a selected
pair with variables \(p,q\),
\[
 L_S=t(p+q)-\tfrac12t^2(p^2+q^2),\qquad
 [t^2](1+\lambda L_S+\lambda^2 L_S^2)
 =-\tfrac{\lambda}{2}(p^2+q^2)+\lambda^2(p+q)^2 .
\]
The weights for \(\lambda=0,1,2\) are \(-1/4,3/2,-1/4\).
They send \(1,\lambda,\lambda^2\) to \(1,1,1/2\), respectively.
The result is \(((p+q)^2-p^2-q^2)/2=pq\). Adding the two
contributions gives \(X_{11}X_{22}+X_{12}X_{21}\).
If the powers were \(7\) and \(11\), the same calculation before
division by \(r\) would give \(7X_{11}X_{22}+11X_{12}X_{21}\).
This illustrates the reason for the different proof in Sections
\ref{s:code}--\ref{s:cut}.
\end{example}

\section{Nullsack with complex square roots}\label{s:roots}

Suppose the data specify each summand only through its square.
The zero-target version asks for a choice of one square root of
\emph{every} datum, with sum zero. It is convenient first to let
the target vary.

\begin{definition}
For \(m\ge1\) let \(\Sg_m\) consist of all
\((b_1,\ldots,b_m,y)\in\C^{m+1}\) for which there are
\(z_1,\ldots,z_m\in\C\) satisfying
\begin{equation}
             z_i^2=b_i\quad(1\le i\le m),\qquad \sum_i z_i=y.
 \label{eq:roots}
\end{equation}
Write \(\Sg^0_m\) for the corresponding problem on \(m\) coordinates
with \(y=0\). No preferred square root is chosen.
\end{definition}

\begin{theorem}\label{t:roots}
The sets \(\Sg_m\) are irreducible hypersurfaces. Both families
\(\Sg_m\) and \(\Sg^0_m\) lie in \(\Npc\setminus\Bo\).
Their Boolean one-test cost is at least \(2^{\Omega(\strong(n))}\)
at length \(n\).
\end{theorem}
\begin{proof}
A complex verifier guesses the \(m\) roots and checks all
\(m+1\) equations in \eqref{eq:roots} with \(O(m)\) operations.
Consider the polynomial
\[
 D(x,y)=\prod_{\sigma\in\sgnset^m}
              \left(y-\sum_i\sigma_i x_i\right).
\]
Changing any one sign of the variables permutes the factors.
Invariance in \(x_i\) forces the coefficient of every odd power
of \(x_i\) to be zero over \(\C\). Hence uniquely
\(D(x,y)=R(x_1^2,\ldots,x_m^2,y)\), with \(R\in\Z[b,y]\).
Every complex \(b_i\) has a square root by Lemma~\ref{l:algebra}(a)
applied to \(t^2-b_i\). All roots then have the form \(\pm x_i\),
also when \(b_i=0\). This proves \(\Sg_m=\V(R)\).

The substitution \(b_i=x_i^2\) is injective on polynomial rings
because it takes distinct monomials to distinct monomials. The
displayed linear factors of \(D\) are distinct and monic in \(y\).
A factor of \(R\) pulls back to a factor of \(D\) invariant under
all independent sign changes. By Lemma~\ref{l:algebra}(b) it uses
a subset of these distinct linear factors. The sign changes act
transitively, so the subset is empty or full. Injectivity proves
that \(R\) is irreducible. The origin is a yes instance, whereas
\(b=0,y=1\) is a no instance.

Fix a successful word of a Boolean one-test verifier. Here and below
a successful word means a word accepting at least one datum.
Proposition~\ref{p:path} applies to the single irreducible \(R\)
and a finite, sound and complete union. Its comparison has the form
\(cR^r\) with \(r>0\). Form this difference and substitute
\[
 b_i=x_i^2,\qquad y=2u+\sum_i x_i .
\]
This takes \(O(m)\) gates, and each sign pattern contributes
\(2(u+x_S)\) for \(S=\{i:\sigma_i=-1\}\). The result is a nonzero
constant times \(\prod_{S\subseteq[m]}(u+x_S)^r\).
Apply Lemma~\ref{l:layer} with \(G\) constant and
\(k=\ell=\lfloor\sqrt m\rfloor\). For large \(m\), \(k\ge2\),
\(k^2+\ell-k\le m\), and every required power equals the same
positive \(r\). The conclusion gives division-free homogeneous
approximations over \(\C\) to the permanent on \(k^2\) independent
variables, of size polynomial in \(m\) and the original branch size.
Since \(n=m+1\) and \(n^{1/3}\le k\le n\) eventually,
Lemma~\ref{l:rate} gives the claimed cost.

Finally \((b,y)\mapsto (b,y^2)\) reduces \(\Sg_m\) to \(\Sg^0_{m+1}\)
with one multiplication. If the sum is \(y\), choose the extra root
\(-y\). Conversely, the extra root is \(y\) or \(-y\), so the sum of
the first \(m\) roots is \(\pm y\). Negate them all if needed. This
also covers \(y=0\). Composition preserves the number of tests on
each word and the length. It transfers the bound for the largest
branch cost, as asserted.
\end{proof}

\begin{example}
For two summands the equation is
\[
 R(b_1,b_2,y)=(y^2-b_1-b_2)^2-4b_1b_2.
\]
At \(y=0\) it becomes \((b_1-b_2)^2\).
This example explains why the zero-target lower bound was obtained by
a reduction, without assuming that specialization preserves irreducibility.
\end{example}

\section{Nullsack in elementary symmetric coordinates}\label{s:symmetric}

For \(x=(x_1,\ldots,x_n)\) define \(\sigma(x)=(e_1(x),\ldots,e_n(x))\)
by
\[
 \prod_{i=1}^n(t-x_i)=t^n-e_1t^{n-1}+e_2t^{n-2}-\cdots+(-1)^ne_n.
\]
Corollary~\ref{c:half} concerned a list supplied explicitly. We now use the following problems of Prunescu \cite[Definition 1]{Symmetric}.

\begin{definition}
In \(\mathsf{SSS}\) the data \(c\in\C^n\) are accepted if there
is a list \(x\) with \(\sigma(x)=c\) and a nonempty subset of its
positions summing to zero. In \(\mathsf{SSS}(j,2j)\) the length is
\(n=2j\) and the subset must have exactly \(j\) positions. Repeated
roots occupy separate positions.
\end{definition}

Every \(c\) occurs, since the monic polynomial with these coefficients
splits over \(\C\) by Lemma~\ref{l:algebra}(a). Its multiset of
roots is unique by factorization, so all lists above \(c\) differ
only by a permutation. This gives a direct description of the equations.

\begin{lemma}\label{l:symmetric}
For \(1\le j\le n\) there is an irreducible polynomial \(B_{n,j}\)
over \(\C\), with integer coefficients, such that
\[
           B_{n,j}(\sigma(x))=\prod_{|S|=j}x_S .
\]
For distinct \(j\) these polynomials are nonassociate.
\end{lemma}
\begin{proof}
The product is symmetric and homogeneous with integer coefficients.
To express it in the \(e_i\), take the largest monomial in lexicographic
order \(x_1>\cdots>x_n\). Its exponents satisfy
\(a_1\ge\cdots\ge a_n\) by symmetry. Put \(a_{n+1}=0\).
The product \(\prod_{i=1}^ne_i^{a_i-a_{i+1}}\) has precisely
that leading monomial with coefficient one, since the leading term
of \(e_i\) is \(x_1\cdots x_i\). Subtract the integer multiple
which cancels it. The remainder is symmetric of the same homogeneous
degree or zero, so the finite list of possible monomials ensures
termination. Substitution by \(\sigma\) is injective on polynomials
by surjectivity on points and Lemma~\ref{l:algebra}(a).
Every factor of \(B_{n,j}\) therefore pulls back to a symmetric
factor of the displayed product. Each linear factor occurs once.
Unique factorization and transitivity of coordinate permutations
on \(j\)-subsets force any such factor to be constant or to use
the entire product. This proves irreducibility. Distinct \(j\)'s
give disjoint lists of nonassociate linear factors after substitution.
\end{proof}

\begin{theorem}\label{t:symmetric}
Both symmetric problems belong to \(\Npc\setminus\Bo\).
Their Boolean one-test cost is at least \(2^{\Omega(\strong(n))}\).
\end{theorem}
\begin{proof}
The verifier guesses \(x_1,\ldots,x_n\) and additional complex
numbers \(b_1,\ldots,b_n\). It checks \(b_i(b_i-1)=0\) for each
\(i\), so the positions with \(b_i=1\) specify a subset. For
\(\mathsf{SSS}\) it requires \(\sum_i b_i\ne0\). For
\(\mathsf{SSS}(j,2j)\) it requires \(\sum_i b_i=j\).
Both checks have the intended meaning because the characteristic
is zero. In either case it verifies \(\sum_i b_ix_i=0\) and
\(\sigma(x)=c\).
To compute the elementary symmetric functions use \(e_0=1\),
initially \(e_i=0\) for \(i>0\), and at position \(h\) update
\(e_i\leftarrow e_i+x_he_{i-1}\) for \(i=h,\ldots,1\) in
descending order. This multiplies the generating polynomial by
\(1+x_ht\) and costs \(O(n^2)\) gates in total. The checks use
polynomially many tests.

For the first problem the equation is \(\prod_{i=1}^n B_{n,i}=0\).
For the second it is \(B_{2j,j}=0\). Indeed, all lists for the same
data differ by a permutation and the subset property is invariant
under these permutations. In either case the elementary symmetric coordinates of the zero list give a yes
instance, and those of the all-ones list give a no instance.
For \(n\ge2\) let \(j=\lfloor n/2\rfloor\), restricting to even \(n\) for the
second problem. The displayed equations contain \(B_{n,j}\).
Their factors satisfy all irreducibility and distinctness conditions
of Proposition~\ref{p:path} by Lemma~\ref{l:symmetric}. Hence among
the finitely many Boolean words there is one whose comparison contains
\(B_{n,j}\) to a positive power, with no factors outside the stated list.

Substitute \(c=\sigma(x)\) using the same \(O(n^2)\) gates. The
comparison becomes a scalar times a product of subset sums whose
exponents depend only on subset size. In particular every \(j\)-subset
has the same positive exponent. Rename \(x_n=u\). The factors
omitting \(u\) form a nonzero constant times a product of nonempty
subset sums, and those containing \(u\) have a common positive
power on \(\ell=j-1\) of the \(m=n-1\) remaining positions.
Set \(k=\lfloor\sqrt j\rfloor\). For large \(n\),
\(2\le k\le j-1\) and
\[
          k^2+\ell-k\le j+j-1-k\le n-1 .
\]
Thus Lemma~\ref{l:layer} supplies homogeneous degree-\(k\)
approximations over \(\C\) in \(k^2\) independent entries, with
division-free size polynomial in \(n\) and the maximum branch cost.
Here \(n^{1/3}\le k\le n\) for large \(n\), so Lemma~\ref{l:rate}
applies with all its hypotheses verified.
\end{proof}

\section{An irreducible cyclic equation}\label{s:cyclic}

This family isolates the distinction between Boolean guesses and a
single complex witness. The witness chooses one of many roots of
\(w^M=T\). The exponents in a polynomial evaluated at that root
are arranged so that summing over the roots extracts the permanent.

\begin{definition}[The cyclic family]\label{d:cyc}
Fix \(k\ge2\) and use row and column indices \(0,\ldots,k-1\).
Set
\[
 b=k+1,\qquad L=b^k,\qquad h=2^k,\qquad
 M=hL,\qquad D=\sum_{j=0}^{k-1}b^j=(L-1)/k .
\]
For \(X=(X_{ij})\) put
\[
 H_X(w)=w^{h(L-D)}
           \prod_{i=0}^{k-1}\left(\sum_{j=0}^{k-1}
                           X_{ij}w^{h b^j}\right).
\]
The problem \(\Cy_k\) has data \(X,T,a,s,Y\) of length \(n=k^2+4\).
It asks whether
\begin{equation}
      \exists w\in\C\qquad w^M=T,\qquad Y=aw+sH_X(w).
 \label{eq:cyc}
\end{equation}
\end{definition}

The verifier uses the displayed two equalities. The exponents have
\(O(k\log k)\) binary digits. They can be generated by ordinary
integer arithmetic on the length parameters in polynomial time.
For an exponent with \(r\) digits one can form the successive squares
\(w,w^2,\ldots,w^{2^{r-1}}\) and multiply those corresponding to
digits equal to one, with fewer than \(2r\) multiplications. Reuse
the \(k\) column powers in every row. All arithmetic and discrete
work is polynomial in \(n\), with no test of \(w\) other than
\eqref{eq:cyc}. This proves membership in \(\Nt\).

\begin{lemma}[Equation and irreducibility]\label{l:cyc}
There is a monic polynomial in \(Y\),
\begin{equation}
 E_k(X,T,a,s,Y)=\prod_{w^M=T}\bigl(Y-aw-sH_X(w)\bigr),
 \label{eq:E}
\end{equation}
with integer coefficients, irreducible over \(\C\). The product
counts roots with multiplicity. Its zero set is exactly \(\Cy_k\).
\end{lemma}
\begin{proof}
To justify polynomiality and the coefficient ring, let
\(A=\Z[X,T,a,s,Y]\). In \(A[W]/(W^M-T)\) every class has a unique
representative of degree less than \(M\), by division by the monic
polynomial. Take the determinant of the \(M\times M\) matrix of
multiplication by \(Y-aW-sH_X(W)\) in the basis
\(1,W,\ldots,W^{M-1}\). This determinant belongs to \(A\). At any
complex specialization with \(T\ne0\) the \(M\) roots are distinct.
Indeed a repeated root would satisfy \(Mw^{M-1}=0\), hence \(T=0\).
Evaluation at the roots is an isomorphism of complex vector spaces
because a polynomial of degree less than \(M\) vanishing on them
all is zero. In evaluation coordinates multiplication is diagonal
and its determinant is the product in \eqref{eq:E}. At \(T=0\)
multiplication by a positive power of \(W\) is strictly triangular,
and \(H_X(0)=0\), so the determinant is \(Y^M\), exactly the stated
product. This proves polynomiality, monicity and the zero-set claim
at every specialization.

For irreducibility substitute \(T=z^M\) with \(z\) an indeterminate
and put \(\zeta=\exp(2\pi\iu/M)\). This substitution is injective
on polynomial rings. The resulting polynomial factors into
\[
        Y-a\zeta^j z-sH_X(\zeta^j z),\qquad 0\le j<M .
\]
These monic linear polynomials in \(Y\) are irreducible and pairwise
distinct by their coefficients of \(a\). As an identity in the new
variables, the factorization follows also from equality at all complex
points and Lemma~\ref{l:algebra}(a). A factor coming from the original
ring is invariant under \(z\mapsto\zeta z\). By unique factorization
it selects a subset of the displayed factors, and that subset is
invariant under a cyclic permutation of all \(M\) indices. It is
therefore empty or full. Injectivity gives irreducibility in the
original ring.
\end{proof}

\begin{lemma}[Sum over the roots]\label{l:trace}
For every \(T\in\C\),
\begin{equation}
                     \sum_{w^M=T}H_X(w)=MT\,\Per_k(X).
 \label{eq:trace}
\end{equation}
\end{lemma}
\begin{proof}
In the product defining \(H_X\), let \(f(i)\) be the column chosen
in row \(i\), and \(m_j\) the number of choices of column \(j\).
The resulting monomial has exponent of \(w\)
\[
                 e=h\left(L-D+\sum_j m_j b^j\right).
\]
Here \(L>D\), and \(\sum_jm_j b^j\le k b^{k-1}<L\), so \(0<e<2M\).
Choose \(z\) with \(z^M=T\), which exists by
Lemma~\ref{l:algebra}(a). The sum of the powers is
\(z^e\sum_{j=0}^{M-1}\zeta^{je}\). The finite geometric sum is zero
unless \(M\mid e\), in which case it is \(M\). This formula also
works at \(z=0\) because \(e>0\). The only possible multiple is \(M\).
It requires \(\sum_jm_jb^j=D\), and \(0\le m_j\le k<b\). Uniqueness
of the base-\(b\) digits now gives \(m_j=1\) for every \(j\).
The surviving choices are exactly the permutations, each with
factor \(Mz^M=MT\).
\end{proof}

\begin{theorem}[Exact recovery from one comparison]\label{t:cyc}
If a finite union of one-test branches decides \(\Cy_k\), a successful
branch of arithmetic cost \(S\) gives an exact complex circuit for
\(\Per_k\) with at most \(4(S+1)+1\) gates. Consequently
\[
  \Cy\in\Nt\setminus\Bo,\qquad
  \Cy\notin\No,\qquad S\ge 2^{\Omega(\strong(n))}.
\]
\end{theorem}
\begin{proof}
The equation of Lemma~\ref{l:cyc} is nonconstant and irreducible.
At \(T=0\), \(Y=0\) gives a yes instance and \(Y=1\) a no instance.
Proposition~\ref{p:path} therefore applies to this proper hypersurface
and the finite family of branches. After at most one subtraction
the comparison of any successful branch is
\(F=\gamma E_k^\mu\), \(\gamma\in\C^\times,\ \mu\ge1\).
Use the specialization
\[
                       *=\{T=1,\ a=0,\ Y=1,\ s=0\}.
\]
First differentiate with respect to \(s\), keeping the full matrix
of independent variables. Along \(T=Y=1,\ a=0\) the product is
\(\prod_{w^M=1}(1-sH_X(w))\). In particular \(E_k|_*=1\).
By the product rule and Lemma~\ref{l:trace} at \(T=1\),
\begin{equation}
       F|_*=\gamma,\qquad
       (\partial_sF)|_*=-\gamma\mu M\,\Per_k(X).
 \label{eq:cycderiv}
\end{equation}
Joint computation of the derivative and value costs at most
\(4(S+1)\) gates by the first part of Lemma~\ref{l:series}, since
\(F\) is a division-free circuit and \(s\) is one of its coordinates.
Substitute the four constants and multiply once by
\(-1/(\gamma\mu M)\). This scalar exists in characteristic zero.
Its use is nonuniform. The argument does not require an algorithm
for finding \(\mu\) from a circuit description.

Now \(n=k^2+4\), so \(n^{1/3}\le k\le n\) for large \(n\).
The constructed circuit is exact, division-free and over \(\C\),
on the \(k^2\) independent entries, with the size just proved.
Lemma~\ref{l:rate} gives the claimed lower bound. Existence of a
successful word follows from nonemptiness. The membership was
verified after Definition~\ref{d:cyc}. Finally
Corollary~\ref{c:witness} applies because \(\Cy_k\) is a proper
hypersurface. It would turn a one-test complex verifier into a
deterministic one-test circuit, which is already excluded.
\end{proof}

\begin{example}[Checking the derivative for \(k=2\)]
Here \(b=3,\ L=9,\ D=4,\ h=4,\ M=36\). The expansion is
\[
 H_X(w)=X_{00}X_{10}w^{28}
 +(X_{00}X_{11}+X_{01}X_{10})w^{36}
 +X_{01}X_{11}w^{44}.
\]
For \(X=\left(\begin{smallmatrix}1&2\\3&4\end{smallmatrix}\right)\)
the coefficients are \(3,10,8\). The sum over the \(36\)-th roots
of unity is \(360\). If the comparison is \(F=3E_2^2\), the derivative
in \eqref{eq:cycderiv} is \(-2160\). Multiplying by
\(-1/(3\cdot2\cdot36)\) recovers \(10\).
\end{example}

\begin{corollary}[Three additional coefficients]\label{c:marked}
The same Boolean one-test and complex one-test lower bounds hold if
one replaces \(H_X(w)\) by
\[
        H_X(w)+c_1w^h+c_2w^{M-h}+c_3w^{M-2h}
\]
and adds \(c_1,c_2,c_3\) to the data. The two-test upper bound remains.
\end{corollary}
\begin{proof}
Setting the three coordinates to zero gives the original problem,
without increasing cost or the number of tests. Lengths \(k^2+7\)
and \(k^2+4\) have asymptotically equal logarithms. The extra powers
are positive and have \(O(k\log k)\) digits, so the same verifier
evaluates them by squaring. Irreducibility also follows from
Lemma~\ref{l:cyc}'s argument, since the coefficient of \(a\) still
distinguishes all factors and the added powers vanish at \(w=0\).
\end{proof}

\section{Common nonzero zeros of quadratics}\label{sec:quad}
Let \(d\ge2\). The data consist of the full coefficient array \(c\) of \(d\)
homogeneous quadratics in \(d\) variables,
\[
 q_i(U)=\sum_{1\le j\le \ell\le d}c_{i,j,\ell}U_jU_\ell,
 \qquad 1\le i\le d .
\]
Each mixed monomial has one coefficient. The length is
\(n=d\binom{d+1}{2}\). The problem \(\Quad_d\) asks whether some
\(U\in\C^d\setminus\{0\}\) satisfies all \(q_i(U)=0\).
A verifier checks that at least one of the \(d\) entries is nonzero
and evaluates the \(d\) forms in \(O(d^3)\) operations. This is a
uniform polynomial-time verifier.

\begin{theorem}[Classical homogeneous resultant]\label{thm:resultant}
Fix \(d\ge1\) and positive integers \(e_1,\ldots,e_d\).
Introduce one indeterminate \(c_{i,\alpha}\) for each \(1\le i\le d\)
and each tuple \(\alpha\) of \(d\) nonnegative integers of sum \(e_i\).
Write \(f_i=\sum_{|\alpha|=e_i}c_{i,\alpha}U^\alpha\), with
\(U^\alpha=\prod_j U_j^{\alpha_j}\).
There is a unique polynomial
\(\operatorname{Res}_{e_1,\ldots,e_d}\in\Z[c]\) with the following
three properties.
\begin{enumerate}[label=\textup{(\roman*)}]
\item At every complex specialization of the coefficients it vanishes
if and only if the \(d\) specialized forms have a common nonzero vector
in \(\C^d\).
\item It has value \(1\) at \((U_1^{e_1},\ldots,U_d^{e_d})\).
\item It is irreducible in \(\C[c]\).
\end{enumerate}
\end{theorem}
\noindent This is the classical resultant theorem
\cite[Chapter~13]{GKZ}, in the normalization of
\cite[Definition~2.1 and the paragraph following it]{BCJS}.

\lead{Application and checks}
There are exactly \(d\) equations in \(d\) variables, all prescribed
degrees are \(2>0\), and the array lists every degree-two monomial once
in each form. The coefficients range over all of \(\C\), including
specializations that make a form zero. The witness condition is a common
nonzero complex vector. Theorem~\ref{thm:resultant} therefore supplies
a single polynomial equality for \(\Quad_d\). Its integer coefficients
can all be generated from \(0,1\) in finitely many steps. We make no assumption
that a proposed decider computes this particular polynomial.

\begin{corollary}\label{c:quad}
The family \(\Quad\) belongs to \(\Npc\setminus\Bo\).
Its Boolean one-test cost is at least \(2^{\Omega(\strong(n))}\).
\end{corollary}
\begin{proof}
Membership was verified above. 
Take \(d=m+1\) and use variables \(Z_1,\ldots,Z_m,W\). Supply
the coefficients of
\begin{equation}
       Z_i^2-b_iW^2\quad(1\le i\le m),\qquad
       \left(yW-\sum_{i=1}^m Z_i\right)^2 .
 \label{eq:quad}
\end{equation}
A witness for \eqref{eq:roots} works with \(W=1\).
Conversely \(W=0\) forces all \(Z_i=0\). Thus a nonzero solution
has \(W\ne0\), and \(z_i=Z_i/W\) satisfies \eqref{eq:roots} since a
complex square vanishes only at zero. The ratios are used solely
in this proof. The array uses \(0,1,2,-b_i,y^2,-2y\), with the last two computed once. It costs at most \(m+3\) arithmetic gates with
free scalars.
Compose each word of a proposed finite one-test solution with
this same substitution. No comparison is added, and correctness
in both directions was just proved. The result is a Boolean
one-test solution for precisely the complex square-root problem
of Theorem~\ref{t:roots} on \(m+1=d\) coordinates.
Hence its largest cost is at least \(2^{\Omega(\strong(d))}\).
Because \(n=d\binom{d+1}{2}=\Theta(d^3)\),
\(\strong(d)=\Theta(\strong(n))\), and the additional \(m+3\)
gates leave the asserted estimate unchanged.
\end{proof}

The classical resultant theorem supplies an intrinsic irreducible
equation for this example. The lower bound itself follows entirely
from the displayed substitution and the square-root argument.

\section{Consequences and the role of the ground field}\label{s:limits}

\subsection{Which classes have been separated?}

\begin{proof}[Conclusion of the proof of Theorem~\ref{t:main}]
Corollary~\ref{c:null} proves (i). Theorems~\ref{t:roots}
and~\ref{t:symmetric} and Corollary~\ref{c:quad} prove (ii).
Theorem~\ref{t:cyc} proves (iii). Proposition~\ref{p:grid} proves \(\Po\subsetneq\No\subseteq\Bo\).
Nullsack is a proper hypersurface, so Corollary~\ref{c:witness}
would convert a polynomial-time one-test complex verifier for it into
a deterministic one-test solution, contradicting Corollary~\ref{c:null}.
Thus \(\No\subsetneq\Bo\). The simulation in \eqref{eq:basic-inclusions}
and the cyclic family give \(\Bo\subsetneq\Npc\).
\end{proof}

In particular \(\Po\subsetneq\Bpc\) and \(\Po\subsetneq\Npc\).
In the convention of Definition~\ref{d:classes} we also get
\(\No\subsetneq\Nt\), since a second test can be left unused and
the cyclic family requires it. This last assertion concerns complex
witnesses with no separate discrete guesses.

\begin{center}
\small
\begin{tabular}{@{}>{\raggedright\arraybackslash}p{.35\linewidth}>{\raggedright\arraybackslash}p{.29\linewidth}>{\raggedright\arraybackslash}p{.29\linewidth}@{}}
\toprule
Family & Polynomial verifier & Excluded in polynomial time\\
\midrule
Nullsack, Knapsack, half-size subsets & Boolean, one test & Complex, one test\\[3pt]
Square-root sums, symmetric subset sums & Complex, polynomially many tests & Boolean, one test\\[3pt]
Cyclic hypersurfaces & One complex number, two tests & Boolean, one test\\[3pt]
Homogeneous quadratics & Complex, polynomially many tests & Boolean, one test\\
\bottomrule
\end{tabular}
\end{center}

Every family in this table has a defining polynomial at each admissible
length. For the first row the exclusion with complex witnesses follows by applying Corollary~\ref{c:witness} to the proper finite unions of hyperplanes in Corollaries~\ref{c:null} and~\ref{c:half}. For the zero-target version take \(R(b,0)\), and for the
quadratic systems use the resultant with the hypotheses checked in
Section~\ref{sec:quad}. Thus a single equality is possible if its
arithmetic cost is unrestricted. In particular the separations in the table
measure the cost of representing a yes set by equations.

\subsection{A second lower bound for the permanent reductions}
For a field \(F\), let \(F[[\varepsilon]]\) denote formal power series in
\(\varepsilon\) and let \(F((\varepsilon))\) allow finitely many negative powers as
well. In the convention of \cite[Definition~1.3 and Section~1.3]{Claude},
a circuit is a finite list. Every entry is a variable, a scalar, or the
sum or product of two earlier entries, possibly the same entry.
\emph{All} entries count, including variables and scalars. It approximates \(f\in F[X]\)
if, using scalars in \(F((\varepsilon))\), it computes
\[
                     f+\varepsilon g,\qquad g\in F[[\varepsilon]][X].
\]
The condition is on the entire output as a formal polynomial in \(X\).
The exact case allows scalars in \(F\) and requires output \(f\).

\begin{samepage}
\begin{theorem}[Claude (Anthropic), circuit bounds {\cite[Theorems~1.1 and~1.4]{Claude}}]\label{thm:claude}
There is an absolute \(b'>0\) such that, for each characteristic
\(p\) (zero or prime), there is an \(N_1(p)\) with the following
property. For every field \(F\) of characteristic \(p\) and every
integer \(N\ge N_1(p)\), every exact circuit for \(\HC_N\)
and every circuit approximating \(\HC_N\) in the preceding sense
has more than
\[
                              N^{\,b'(\log_2 N)^{1/3}}
\]
entries. If \(p\ne2\) this also holds for \(\Per_N\).
\end{theorem}
\end{samepage}

\begin{proposition}[A second proof of superpolynomial cost]\label{p:alternative}
Using Theorem~\ref{thm:claude} in place of Theorem~\ref{t:per}
still gives a lower bound of \(2^{\Omega((\log n)^{4/3})}\) for
all the Boolean one-test problems in Theorem~\ref{t:main}(ii),(iii).
\end{proposition}
\begin{proof}
We check that the condition on the whole approximating polynomial
is satisfied. In Lemma~\ref{l:layer} use \(\tau=\varepsilon\)
formally. Every scalar is a rational function of \(\varepsilon\),
including the inverse of the nonzero constant coefficient in \(t\).
For selected subsets \(\rho_S=1\). Otherwise the denominator of
\(\rho_S\) has nonzero integer constant term, and
\(\rho_S\in\varepsilon\C[[\varepsilon]]\). Formula
\eqref{eq:perlimit} and its finite expansion therefore give
coefficients regular at zero, with the asserted constant terms.
No higher-degree terms are ignored.

The square-root and symmetric reductions used precisely this
construction with all its size and power conditions checked in
Theorems~\ref{t:roots} and~\ref{t:symmetric}. The zero-target
and quadratic problems first use the explicit substitutions proved
there and in Corollary~\ref{c:quad}, preserving division-free
complex arithmetic. For Theorem~\ref{t:cyc} the output is exact.
In all cases the target is the ordinary permanent on
\(k^2\) independent variables over \(\C\) of characteristic
\(0\ne2\). We have \(k=\Theta(n^{1/2})\)
for the root, symmetric and cyclic families, and
\(k=\Theta(n^{1/6})\) for the quadratic family, hence eventually
\(k\ge N_1(0)\).

A nonzero polynomial denominator can be written
\(\varepsilon^a(b_0+b_1\varepsilon+\cdots)\) with \(b_0\ne0\).
The parenthesis has an inverse power series, obtained successively
by equating coefficients in its product with that inverse to
\(1,0,0,\ldots\). Thus every rational scalar belongs to
\(\C((\varepsilon))\). Regular output coefficients have no negative powers
and their constants are precisely the target coefficients.
There are finitely many monomials, giving the required full output
\(\Per_k+\varepsilon g\) with \(g\in\C[[\varepsilon]][X]\).

Write \(v\) for the number of binary arithmetic gates.
Discard gates outside the subcircuit ending at the output.
At most \(2v\) gates of arity zero remain, since each must supply
at least one of the \(2v\) input arrows. The output cannot be
a gate of arity zero for \(k\ge2\). Replace each subtraction \(A-B\)
by \(A+(-1)B\), using at most \(v\) extra multiplication entries
and one shared scalar \(-1\). There are at most \(4v+1\) entries,
all permitted by Theorem~\ref{thm:claude}. Its permanent clause
thus gives \(4v+1>k^{b'(\log k)^{1/3}}\).
In each case \(v\) is at most polynomial in the original branch
cost and \(n\), and \(\log k=\Theta(\log n)\). Taking logarithms
proves the assertion.
\end{proof}

\subsection{Exact polynomial computation over integral domains}

\begin{proposition}\label{p:domains}
Let \(D\) be any commutative integral domain of characteristic zero
with identity. The bound \(2^{\Omega(\rate(n))}\) of
Theorem~\ref{t:null} holds over \(D\) for the same formal products
with arbitrary positive integer multiplicities and nonzero scalar
in \(D\). If the powers on a cardinality satisfy the hypotheses of
Lemma~\ref{l:layer} with \(k\) at least a fixed positive power of
the length and the product has the stated form over \(D\), the
corresponding bound is \(2^{\Omega(\strong(n))}\).
\end{proposition}
\begin{proof}
A proposed circuit uses only finitely many scalars. In the fraction
field of \(D\), take the subfield generated over \(\Q\) by them
and the scalar of the target product. This is possible since \(D\)
is an integral domain of characteristic zero. We explain why this
field embeds in \(\C\). Choose a maximal algebraically independent
sublist of the finite generators, and send it to complex numbers
algebraically independent over \(\Q\). Such numbers may be chosen
one at a time because a field generated by finitely many numbers
over \(\Q\) is countable and has only countably many algebraic
elements over it in \(\C\). Indeed there are countably many
univariate polynomials over it and each nonzero one has finitely
many roots. The remaining generators are algebraic by maximality.
For each one, the transported minimal polynomial has positive degree
and a complex root by Lemma~\ref{l:algebra}(a). Mapping the generator
to this root extends the embedding, since the quotient by its
irreducible minimal polynomial is a field.

The embedding preserves each gate, each formal coefficient identity
and the nonzero scalar. The variables remain independent. The
positive integer powers and the lists of linear factors are unchanged.
For the first assertion the resulting complex products satisfy every
hypothesis of Theorem~\ref{t:null}. For the second, the assumed form
of \(G\), the common positive power and the integer size inequalities
are preserved. Lemma~\ref{l:layer} yields homogeneous approximations
by division-free complex circuits of polynomial overhead on \(k^2\)
independent variables. Here the length is \(n=m+1\), and
\(n^\delta\le k\le\sqrt m\) by assumption and the position count.
Lemma~\ref{l:rate} gives the second estimate.
\end{proof}

For the squarefree products this recovers the order of the estimate
in Theorem~\ref{t:pru}. Indeed the domain is commutative with identity
and characteristic zero and \(n\) may be taken above its absolute
threshold. Directly in the preceding proposition, for \(N_n\)
take one coordinate \(u\), \(m=n-1\), and \(k=\ell=\lfloor\sqrt m\rfloor\).
The factors without \(u\) form \(N_{n-1}\), and all powers are one.
For \(K_n\), negate the \(n\) summands at a cost of at most \(n\) gates, negligible in this estimate. Take \(u=a,\ m=n\) and
the same \(k,\ell\). Then \(G=1\), and all powers at the selected
nonempty cardinality are one. In each case \(k^2\le m\),
\(k\ge2\) eventually, and \(k\) exceeds the cube root of the length
for large \(n\).

The deterministic Nullsack and Knapsack \emph{decision} lower bounds
also hold over any algebraically closed field of characteristic zero.
In that case the proof of Lemma~\ref{l:algebra} works over the field
itself, since it is infinite and univariate splitting is part of
algebraic closure. Proposition~\ref{p:path} then gives exactly the
same formal products, to which Proposition~\ref{p:domains} applies
since a field is an integral domain with identity. The Boolean
verifiers use only ring arithmetic and the constants \(0,1\).

For a general domain the embedding argument transfers formal
identities. It cannot transfer a description of rational points
by itself. For instance, \(x^2+1\) has no rational zero and has
two complex zeros. This is the reason for the field hypothesis
in the decision result.

\subsection{Why the one-test proof stops}

A disjunction of polynomially many equalities computed in total
polynomial arithmetic size could be replaced by testing the product
of their differences. Indeed over a field a finite product is zero
exactly when one factor is zero, and this needs only one fewer
multiplication than the number of factors. Thus the deterministic
lower bounds cover this special use of several comparisons as well.

For an adaptive decision tree, follow the path taking equality
exactly for comparisons whose difference is the zero polynomial.
Let \(A\) be the product of the other differences on this path,
with empty product one. It is nonzero. If the yes set is the proper
hypersurface \(\V(P)\), some point satisfies \(A(x)P(x)\ne0\)
by Lemma~\ref{l:algebra}(a). Thus the chosen path rejects. Every
point with \(A(x)\ne0\) takes it, so \(\V(P)\subseteq\V(A)\).
For an irreducible nonconstant \(P\), Lemma~\ref{l:algebra}(c)
gives \(P\mid A\). For Nullsack it gives divisibility by each
distinct linear factor, hence by their product.

The reverse inclusion can fail. A machine deciding \(x=0\) can
first test \(xy=0\), reject on inequality, and on equality test
\(x=0\). Its first comparison vanishes on the entire unwanted
line \(y=0\).

In general, if \(A=E_k^\mu C\), then at the
specialization of \eqref{eq:cycderiv},
\[
          (\partial_s A)|_*=
           -\mu M\,\Per_k(X)\,C|_*+(\partial_s C)|_* .
\]\nopagebreak[4]
The second term is unconstrained by divisibility alone. Similarly,
a list of accepting conditions on one Boolean branch with more
tests can intersect zero sets and exclude additional components.
The one-test arguments do not exclude these possibilities.
The unrestricted questions \(\Pc\) versus \(\Bpc\),
\(\Bpc\) versus \(\Npc\), and \(\Pc\) versus \(\Npc\) remain open
in this work.

\section{Test bounds over other fields and orderable domains}\label{s:other}

The simplest way to combine equality tests over \(\R\) is to ask
whether a sum of squares is zero. What this verifies is a
\emph{conjunction of equations}. A computation reaching a particular
answer may also require some of its comparisons to have failed.
We determine the effect of this distinction on all three witness
conventions of Section~\ref{s:model}.

Throughout this section, \(D\) is an infinite integral domain and
\(K=\operatorname{Frac}(D)\) its fraction field, unless specified
otherwise. The only test on domain elements is equality.
We write
\[
 V_D(f)=\{x:f(x)=0\},\qquad U_D(f)=\{x:f(x)\ne0\}
\]
in the appropriate power of \(D\).

\subsection{Combining equations and combining inequations}

\begin{lemma}[One equation for simultaneous vanishing]\label{l:combiner}
Suppose that \(K\) is not algebraically closed. There is a fixed
polynomial \(H\in D[X,Y]\) such that, for \(a,b\in D\),
\[
                   H(a,b)=0 \quad\Longleftrightarrow\quad a=b=0 .
\]
When \(D\) is orderable one can take \(H(X,Y)=X^2+Y^2\).
Given a circuit with designated outputs \(f_1,\ldots,f_m\),
one can append \(O(m)\) arithmetic gates to obtain a polynomial
\(H_m(f_1,\ldots,f_m)\) that vanishes precisely when all outputs
are zero. The constant in the gate bound depends only on \(H\).
\end{lemma}
\begin{proof}
This is the equation-combining argument used in Diophantine
definitions \cite[Remark 2.3]{MBS}. We give the construction and
its circuit cost. Since \(K\) is a field which is not algebraically
closed, some nonconstant polynomial over \(K\) has no root in \(K\).
Clearing its finitely many denominators gives
\(p(T)=\sum_{j=0}^d a_jT^j\in D[T]\), \(a_d\ne0\), still without
a root in \(K\). Put
\[
                     H(X,Y)=\sum_{j=0}^d a_j X^j Y^{d-j}.
\]
If \(b\ne0\), then \(H(a,b)=b^d p(a/b)\ne0\) in the fraction
field, hence also in \(D\). If \(b=0\), the value is \(a_da^d\),
which is zero precisely at \(a=0\). The quotient \(a/b\) occurs
only in this proof. The circuit evaluates a polynomial over \(D\).

For an orderable domain, choose a compatible order. Each square
is nonnegative, and the square of a nonzero element is positive.
Thus the sum of two squares has the asserted property. The order
also extends to \(K\) by choosing positive denominators and comparing
cross products. In particular \(T^2+1\) has no root in \(K\).

Use \(H_0=0\), \(H_1(f_1)=f_1\) and for \(j\ge2\) take
\[
             H_j=H(H_{j-1},f_j).
\]
Each step attaches a copy of the fixed subcircuit for \(H\).
The input arrows of this copy come from the previously computed
gates for \(H_{j-1}\) and \(f_j\). Repeated uses of either value
increase fanout and leave the earlier gates in place. The number
of new gates is at most \((m-1)\) times the size of that subcircuit
for \(m\ge1\). Induction gives the required equivalence.
\end{proof}

Independently of the hypothesis on \(K\), in every integral domain
\[
       g_1\ne0\ \land\ \cdots\ \land\ g_s\ne0
                 \quad\Longleftrightarrow\quad
                      \prod_{i=1}^{s}g_i\ne0 .
\]
The empty product is \(1\). The product also combines a disjunction
of equations into one equation. Thus a prescribed list of equalities
and disequalities can be checked with two tests under the hypotheses
of Lemma~\ref{l:combiner}. A single test cannot always do so.

\subsection{Why two deterministic tests can be necessary}

We will repeatedly use the following elementary polynomial fact.
If \(D\) is infinite, \(L\) is any field containing \(D\), and
\(F\in L[X_1,\ldots,X_n]\) is nonzero, some point of \(D^n\)
has \(F(x)\ne0\). The univariate root bound proves the assertion
for \(n=1\). For larger \(n\), first choose values in \(D\) making
one nonzero coefficient in \(X_n\) nonzero by induction, then
choose \(X_n\) outside the finitely many roots. The same proof
allows an arbitrary infinite subset of \(D\) in each coordinate.

\begin{proposition}[A line with one point removed]\label{p:puncture}
For every infinite integral domain define
\[
 A=\{(x,y)\in D^2:x=0,\ y\ne0\},\qquad
 B=D^2\setminus A=\{(x,y):x\ne0\ \text{or}\ y=0\}.
\]
The problems may ignore additional coordinates at any length at
least two. Then
\[
 A\in\DP^{[2]}\setminus\DB^{[1]},\qquad
 B\in\DB^{[1]}\setminus\DP^{[1]}.
\]
In particular \(\DP^{[1]}\subsetneq\DP^{[2]}\) and
\(\DP^{[1]}\subsetneq\DB^{[1]}\).
\end{proposition}
\begin{proof}
Two deterministic tests decide \(A\). Suppose a Boolean verifier
with one test accepts \(A\). Fix the length, setting any unused
coordinates to zero. There are finitely many Boolean words.
By Lemma~\ref{l:fixword} a nonempty accepting set for a fixed word
is a zero set or the complement of a zero set, since a constant
accepting answer is unsound.

An accepting set \(U_D(f)\) contained in \(A\) forces
\(f(x,y)=0\) whenever \(x\ne0\). The polynomial fact above,
on \((D\setminus\{0\})\times D\), gives \(f=0\), so that set is
empty. For \(V_D(g)\subseteq A\) one must have \(g(0,0)\ne0\).
Consequently \(g(0,Y)\) is a nonzero univariate polynomial and
has only finitely many roots in \(D\). Such a word accepts only
finitely many points of the line \(x=0\). A finite union cannot
cover all \(y\ne0\).

For \(B\), guess a bit and test \(x\ne0\) on one choice or
\(y=0\) on the other. If \(B\) had a deterministic one-test
solution, interchanging its final answers would give such a
solution for \(A\). This contradicts the preceding argument.
\end{proof}

The obstruction already occurs for a fixed pair of coordinates.
In contrast, the Nullsack lower bound in Theorem~\ref{t:null}
concerns a family admitting a single equation at each length.

\begin{proposition}[Successive deterministic test bounds]\label{p:levels}
Suppose \(D\) is infinite and admits a polynomial \(H\) as in
Lemma~\ref{l:combiner}. For every fixed \(r\ge1\),
\[
                      \DP^{[r]}\subsetneq\DP^{[r+1]} .
\]
\end{proposition}
\begin{proof}
Put \(m=2^r\). On the first \(m\) coordinates let \(j\) be the
length of the initial string of zero coordinates, with
\(0\le j\le m\). Accept when \(j\) is odd. Each question
\(j\ge h\), for \(1\le h\le m\), is one equality by applying the
given polynomial repeatedly to the first \(h\) coordinates.
Halving the interval of possible integers at each question
determines \(j\) in at most \(\lceil\log(m+1)\rceil=r+1\) tests.

Suppose a deterministic computation used at most \(r\) tests.
Fix length \(m\) and write its finitely many comparison differences
as polynomials, one at each possible test in its decision tree.
Let \(V_i\) be the coordinate subspace given by the first \(i\)
coordinates being zero. In \(V_i\) choose a point at which every
comparison polynomial whose restriction to \(V_i\) is nonzero
takes a nonzero value. For \(i<m\) also require \(x_{i+1}\ne0\).
Such a point exists by the polynomial fact applied to the product
of the finitely many nonzero restrictions and, when needed,
\(x_{i+1}\). For \(i=m\) take the origin. The chosen point has
\(j=i\).

For a fixed comparison polynomial the outcome on these points
is equality precisely for the indices \(i\) where the restriction
to \(V_i\) is identically zero. Since \(V_{i+1}\subseteq V_i\),
these indices form a final interval. Each prescribed path imposes
an intersection of initial or final intervals. Therefore each
terminal answer is reached along its path by an interval of
indices. Such an interval contains at most one index because
the required answers alternate. A binary tree of depth at most
\(r\) has at most \(2^r\) terminal paths by induction on depth.
There are \(m+1=2^r+1\) chosen points, a contradiction.
\end{proof}

\subsection{Verifying a guessed computation with two tests}

\begin{theorem}[Two tests for either witness convention]\label{t:two}
Let \(D\) be an infinite domain whose fraction field is not
algebraically closed. Then
\[
           \DB^{[2]}=\DB,\qquad \DN^{[2]}=\DN .
\]
In particular
\begin{equation}\label{eq:two-boolean}
    \DP^{[1]}\subsetneq\DB^{[1]}
         \subsetneq\DB^{[2]}=\DB .
\end{equation}
\end{theorem}
\begin{proof}
Fix a uniform verifier running in at most \(T=T(n)\) steps,
with \(T\) a polynomial at least \(n\) and at least the witness
length. Make the final state repeat itself until step \(T\).
The domain and fraction field meet the hypotheses of
Lemma~\ref{l:combiner}. We may therefore combine any polynomial
list of equations at linear additional arithmetic cost.

\emph{Boolean words.}
Guess the original word and a further word of \(T\) bits specifying
the proposed outcome at every step that performs an equality test.
Ignore bits at other steps. Follow the proposed computation.
Evaluate all its arithmetic gates, recording the difference \(h\)
at each comparison. Use the guessed bit to choose the next
instruction, without testing \(h\). Put \(h\) in the list of
required zeros if equality is claimed and in the list of required
nonzeros otherwise. Reject a computation that fails to reach the
accepting state. This last check uses only discrete information.

Let \(P\) be the polynomial obtained by combining the required
zeros and \(Q\) the product of the required nonzeros. Test
\(P=0\) and \(Q\ne0\). Since the program follows the discrete
choices and \(D\) has no zero divisors, these tests pass precisely
when all proposed outcomes are correct. Induction on the steps
then identifies the simulated computation with the actual one.
Conversely an accepting computation supplies the required word.
The two lists have total length at most \(T\).

\emph{Witnesses in \(D\).}
The preceding use of guessed bits to direct control needs a
different implementation for a domain witness. We give one that
has a fixed sequence of arithmetic gates before the two tests.
The witness includes the original domain tuple, the proposed
values of all discrete bits during the computation and the
proposed contents of all domain cells. There are only \(O(T)\)
accessible cells on each of a fixed number of tapes and \(T+1\)
times. Encode every finite state, discrete tape symbol and head
position by indicator coordinates, one for each possible choice.
Include a proposed comparison outcome for each time step.
Require \(b(b-1)=0\) for each indicator and each proposed outcome
\(b\). This forces a bit in every integral domain.

For each group of indicators enforce exactly one choice. For
example, compute the successive sums \(s_i=s_{i-1}+b_i\) starting
at \(s_0=0\), require \(s_{i-1}b_i=0\) at each step, and require
\(s_{\rm last}=1\). These equations forbid a second \(1\) even
in positive characteristic. If \(b_i\) selects a cell of a tape
whose proposed contents are \(v_i\), the quantity read is
\(\sum_i b_i v_i\). Writing \(v\) at the selected cell is checked
by equating each proposed next value to
\[
                        b_i v+(1-b_i)v_i .
\]
The remaining head positions and discrete states are checked
against the finite transition table. More explicitly, form for
each transition the product of the indicators of its required
state and scanned symbols, including the proposed comparison
outcome if applicable. These products select exactly one transition.
For each next coordinate equate its proposed value to the sum
of its candidate updates multiplied by the corresponding products.
For an arithmetic instruction the candidate update is the sum,
difference or product of the scanned domain elements. Initialization,
unchanged cells and final acceptance are checked by equations too.

For a proposed comparison with difference \(h\), use \(b=1\) for
equality and \(b=0\) for disequality. The two conditions
\begin{equation}\label{eq:test-bit}
                       bh=0,\qquad b+(1-b)h\ne0
\end{equation}
are exact once \(b(b-1)=0\) is imposed. If the comparison is
active only when an indicator \(a=1\), use \(abh=0\) and
\((1-a)+a(b+(1-b)h)\ne0\). Here \(a\) records that the instruction
is a comparison, independently of its proposed outcome. For
\(a=0\) both conditions are automatic.

This constructs polynomially many equations and disequalities
in the data and the enlarged witness. The loops over times,
cells and the fixed transition table have polynomial bounds
depending only on \(n\). Every check described so far constructs
an arithmetic expression, without executing an equality test.
Combine the equations into \(P=0\) and the disequalities into
\(Q\ne0\) as before. An accepting computation gives a witness
satisfying both. Conversely the initialization equations and
the unique transition at each step, together with
\eqref{eq:test-bit}, force the genuine computation by induction.
The prescribed final state then proves acceptance.

Both reverse inclusions follow by forgetting the test bound.
The first strict inclusion in \eqref{eq:two-boolean} follows from
\(B\) in Proposition~\ref{p:puncture}. The same proposition gives
\(A\in\DP^{[2]}\subseteq\DB^{[2]}\) outside \(\DB^{[1]}\).
\end{proof}

\begin{example}[A computation with a failed equality]\label{ex:failed}
Over an orderable domain suppose an accepting path requires
\[
              x+y=0,\qquad xy-1\ne0,\qquad x-z=0.
\]
Let \(p=x+y,\ q=xy-1,\ r=x-z\). Append multiplication gates
for \(p^2\) and \(r^2\) and an addition gate for their sum.
The two final comparisons are \(p^2+r^2=0\) and \(q\ne0\).
If the domain is a field, an additional witness \(v\) permits
the single comparison
\[
                  p^2+r^2+(qv-1)^2=0 .
\]
All three terms must vanish because the field is orderable. The
third term can be made zero precisely when \(q\ne0\) because
the field contains \(q^{-1}\) in that case. No division gate
occurs. Over \(\Z\) the data \(x=z=1,\ y=-1\) give \(q=-2\).
They satisfy the three original conditions but admit no integer
\(v\) with \(qv=1\).
\end{example}

\subsection{When can a domain witness reduce two tests to one?}

\begin{definition}\label{d:nonzero}
Nonvanishing has an \emph{existential definition by one equation}
over \(D\) if there is a fixed \(h\ge0\) and a polynomial
\(J\in D[T,Z_1,\ldots,Z_h]\) such that, for every \(t\in D\),
\[
             t\ne0\quad\Longleftrightarrow\quad
                    \exists z\in D^h\quad J(t,z)=0 .
\]
The coefficients of \(J\) are permitted among the program constants.
\end{definition}

\begin{theorem}[Criterion for one test]\label{t:criterion}
For an infinite integral domain \(D\) whose fraction field is
not algebraically closed, the following are equivalent.
\begin{enumerate}[label=\textup{(\roman*)}]
\item \(\DN^{[1]}=\DN\).
\item \(\DB^{[1]}\subseteq\DN^{[1]}\).
\item Nonvanishing has an existential definition by one equation
over \(D\).
\end{enumerate}
\end{theorem}
\begin{proof}
By \eqref{eq:basic-inclusions}, (i) implies (ii).
Assume (ii), and consider the problem \(B\) of
Proposition~\ref{p:puncture} at length two. A one-test domain
verifier accepts it. By Lemma~\ref{l:fixword} its acceptance
condition is an existential equation or an existential disequality
in \(x,y,z\), since \(B\) is neither empty nor universal.

An existential disequality would have the form
\(\exists z\ F(x,y,z)\ne0\). For each fixed \(z\) the polynomial
\(F(0,Y,z)\) vanishes at every nonzero \(y\), because all such
points \((0,y)\) are rejected. Infinitude forces it to vanish
at zero too. This excludes every witness at \((0,0)\), which
must be accepted. Thus \(B\) has an existential equation.
Setting \(y=1\) defines precisely \(x\ne0\), proving (iii).

Assume (iii) and take any verifier for a problem in \(\DN\).
The domain and fraction field satisfy the assumptions of
Theorem~\ref{t:two}. Its construction gives the simultaneous
requirements \(P=0\) and \(Q\ne0\) on a polynomial-length domain
witness, with \(P,Q\) computed before testing. Append the \(h\)
coordinates of Definition~\ref{d:nonzero} and test
\[
                         H\big(P,J(Q,z)\big)=0 .
\]
The two arguments lie in \(D\), so Lemma~\ref{l:combiner} applies.
The new comparison is equivalent to the two requirements after
existential quantification over \(z\). The extra subcircuits are
fixed, giving (i).
\end{proof}

\subsection{Infinite fields that are not algebraically closed}

For a field \(K\), nonvanishing has the definition
\(t\ne0\Longleftrightarrow\exists v\ tv=1\).
Thus if \(K\) is infinite and not algebraically closed,
Theorem~\ref{t:criterion} applies with \(D=K\), whose fraction
field is \(K\), and gives \(\KN^{[1]}=\KN\).

To determine strictness relative to \(\KB\), we give a direct
proof. The connection with elimination of quantifiers for fields
is discussed by Chapuis and Koiran \cite[pp.~9--10]{CK}. Here
we exhibit a particular existential equation for which even a
finite family of Boolean computations at one fixed length fails.

\begin{lemma}[Constancy away from a polynomial zero set]\label{l:dense}
For any infinite domain \(D\) and fixed length \(n\), a problem
in \(\DB\) has a nonzero polynomial \(G\in D[X_1,\ldots,X_n]\)
such that the decision is constant on \(U_D(G)\).
In particular its set of yes instances at length one is finite or
cofinite, meaning that its complement is finite in the latter case.
\end{lemma}
\begin{proof}
There are finitely many Boolean words at the given length.
For each one, expand the computation up to its time bound as a
finite tree of comparisons. The arithmetic on a path up to each
comparison gives a polynomial difference. Multiply all differences
that are nonzero as formal polynomials, over all the trees. The
empty product is \(1\), and the domain property makes the product
\(G\) nonzero. On \(U_D(G)\) each comparison of a nonzero polynomial
with zero fails, and each identically zero difference gives equality.
Every word therefore has a fixed decision there, and so does their
union. The univariate assertion follows from the root bound.
\end{proof}

\begin{theorem}[Field hierarchy]\label{t:fields}
For every infinite field \(K\) that is not algebraically closed,
in the ring language with equality,
\[
 \boxed{\displaystyle
 \KP^{[1]}\subsetneq\KB^{[1]}
   \subsetneq\KB^{[2]}=\KB
   \subsetneq\KN^{[1]}=\KN .}
\]
In particular, with polynomially many equality tests,
\[
      \KP\subseteq\KB\subsetneq\KN,
      \qquad\text{hence}\qquad \KP\ne\KN .
\]
\end{theorem}
\begin{proof}
The first two strict inclusions and \(\KB^{[2]}=\KB\) follow
from Theorem~\ref{t:two} since \(K\) is infinite and is its own
fraction field. The equality on the right was checked above.
It remains to show that \(\KB\subseteq\KN\) from
\eqref{eq:basic-inclusions} is strict.

\emph{The case of missing \(p\)-th roots.}
Suppose the characteristic is a prime \(p\) and
\(K^p=\{z^p:z\in K\}\ne K\). The problem
\(\exists z\ x=z^p\) uses one equality and a fixed power.
The map \(z\mapsto z^p\) is additive by binomial expansion and
injective because \(K\) is a field. Its image is therefore an
infinite additive subgroup. For \(a\notin K^p\) the disjoint
translate \(a+K^p\) is infinite too. This contradicts the unary
conclusion of Lemma~\ref{l:dense} for a Boolean solution.

\emph{Characteristic zero, or \(K^p=K\) in characteristic \(p\).}
Choose a monic irreducible polynomial \(f\in K[t]\) of degree
\(d>1\), by taking an irreducible factor of a polynomial without
a root in \(K\). Its formal derivative is nonzero. This is immediate
in characteristic zero. In positive characteristic a zero derivative
would make all exponents multiples of \(p\), and \(K^p=K\) would
make \(f\) a \(p\)-th power, contradicting irreducibility.
Hence \(f\) and its derivative are relatively prime by their degrees.
In a splitting field \(L\) the roots \(\alpha_1,\ldots,\alpha_d\)
are distinct, since a repeated root would also annihilate the
derivative. Such an \(L\) may be constructed by adjoining one root
at a time using the quotient by an irreducible factor, until all
factors are linear.

Given the \(d\) coefficients below of a monic degree-\(d\)
polynomial, ask whether it has a root in \(K\). In symbols, require
\begin{equation}\label{eq:kroot}
       \exists z\in K\qquad z^d+c_1z^{d-1}+\cdots+c_d=0 .
\end{equation}
Horner's rule evaluates this equation with \(d\) multiplication
and \(d\) addition gates, followed by one test. We show that
for every nonzero \(G\in K[c_1,\ldots,c_d]\) there are both a yes
and a no instance in \(U_K(G)\). This will contradict
Lemma~\ref{l:dense} at length \(d\). One may ignore all further
coordinates at longer lengths.

Let \(S(r_1,\ldots,r_d)\) be the coefficient tuple of
\(\prod_{i=1}^d(t-r_i)\). Its \(i\)-th entry is \((-1)^i e_i(r)\).
Substitution by \(S\) takes a nonzero polynomial to a nonzero
polynomial over any field. Indeed, the leading monomial in
lexicographic order of \(\prod_i e_i^{a_i}\) has exponents
\[
             (a_1+\cdots+a_d,\ a_2+\cdots+a_d,\ \ldots,\ a_d).
\]
Distinct tuples \((a_i)\) give distinct leading monomials, and
the signs are nonzero also in characteristic two. Thus
\(G(S(r))\ne0\) as a polynomial. Since \(K\) is infinite, choose
\(r\in K^d\) at which it is nonzero. The resulting polynomial
splits over \(K\), giving the yes instance.

To obtain a no instance, take \(u=(u_0,\ldots,u_{d-1})\) and put
\[
       r_i(u)=\sum_{j=0}^{d-1}u_j\alpha_i^j,\qquad
       V=(\alpha_i^j)_{1\le i\le d,\ 0\le j<d}.
\]
Thus \(r(u)=Vu\). The matrix \(V\) is invertible over \(L\),
since a vector in its kernel would give a polynomial of degree
less than \(d\) vanishing at all \(d\) distinct roots. Consequently
\(u_1G(S(Vu))\) is a nonzero polynomial over \(L\).
The polynomial fact preceding Proposition~\ref{p:puncture}
applies with the infinite subset \(K\subseteq L\). Choose
\(u\in K^d\) with \(u_1G(S(Vu))\ne0\).

Two points require verification. First \(S(Vu)\) lies in \(K^d\).
Each entry is a symmetric polynomial over \(K\) in
\(\alpha_1,\ldots,\alpha_d\). For completeness, cancel its
lexicographically largest monomial of exponents
\(b_1\ge\cdots\ge b_d\) by subtracting a scalar multiple of
\(\prod_{i=1}^d e_i^{b_i-b_{i+1}}\), where \(b_{d+1}=0\).
Symmetry gives the stated ordering of the exponents. This operation
preserves symmetry, decreases the largest monomial and never
increases the degree. Only finitely many monomials of bounded
degree occur, so it expresses the entry in the elementary
symmetric functions of the roots of \(f\). Those functions lie
in \(K\) by its coefficients.

Second, none of the \(r_i(u)\) is in \(K\). If \(r_i(u)=c\in K\),
then \(\sum_{j=0}^{d-1}u_jt^j-c\) is nonzero since \(u_1\ne0\).
It has degree below \(d\) and vanishes at \(\alpha_i\), contradicting
irreducibility of \(f\) by division with remainder and the
B\'ezout identity in \(K[t]\). These \(r_i(u)\) are all the roots
of the polynomial with coefficient tuple \(S(Vu)\). That tuple
is the required no instance with \(G\ne0\).

In each case we have a problem in \(\KN^{[1]}\setminus\KB\).
Since \(K\) is a domain, \eqref{eq:basic-inclusions} gives
\(\KP\subseteq\KB\). The same problem therefore proves
\(\KP\ne\KN\).
\end{proof}

\begin{example}[The quadratic case]
If \(K\) has characteristic zero and \(a\in K\) is a nonsquare,
use \(f(t)=t^2-a\). With \(u_1\ne0\) the two roots
\(u_0\pm u_1\sqrt a\) give the polynomial
\[
                t^2-2u_0t+u_0^2-au_1^2 .
\]
Its coefficients belong to \(K\), but neither root does. The
two parameters in this example illustrate why the no instances
in the proof cannot all be confined to a fixed proper zero set.
\end{example}

\subsection{Orderable domains and the role of nonunits}

\begin{theorem}[Domain hierarchy]\label{t:orderable}
Let \(D\) be an orderable domain. In the equality-only model,
\[
 \boxed{\displaystyle
 \DP^{[1]}\subsetneq\DB^{[1]}\subsetneq\DB^{[2]}=\DB
              \subsetneq\DN^{[2]}=\DN .}
\]
For unrestricted polynomial-time computation this gives
\[
      \DP\subseteq\DB\subsetneq\DN,
      \qquad\text{hence}\qquad \DP\ne\DN .
\]
In fact, the problem of deciding whether an element of \(D\) is
a square belongs to \(\DN^{[1]}\setminus\DB\).
The unrestricted separation holds in both of the following cases.
\begin{enumerate}[label=\textup{(\roman*)}]
\item If nonvanishing has an existential definition by one equation
over \(D\), then \(\DB\subsetneq\DN^{[1]}=\DN\).
\item Otherwise \(\DN^{[1]}\) is incomparable under inclusion with
each of \(\DB^{[1]}\) and \(\DB\), and
\(\DN^{[1]}\subsetneq\DN^{[2]}\).
\end{enumerate}
\end{theorem}
\begin{proof}
A compatible order gives \(1>0\), hence
\(0<1<1+1<\cdots\). Thus \(D\) is infinite of characteristic zero.
Its fraction field is orderable by the argument in
Lemma~\ref{l:combiner}, so \(T^2+1\) has no root there.
Theorem~\ref{t:two} gives both two-test equalities and
\eqref{eq:two-boolean}.

Consider the unary problem
\[
                        \exists z\in D\qquad x=z^2 .
\]
It belongs to \(\DN^{[1]}\) by one multiplication and one equality.
There are infinitely many distinct positive integer squares in
\(D\). Their negatives are distinct and none is a square.
Thus both the set and its complement are infinite, contradicting
Lemma~\ref{l:dense} for a Boolean solution. This proves
\(\DN^{[1]}\not\subseteq\DB\), and \eqref{eq:basic-inclusions}
gives \(\DP\subseteq\DB\subsetneq\DN\). In particular no
deterministic polynomial-time program decides the square problem,
so \(\DP\ne\DN\).

The hypotheses of Theorem~\ref{t:criterion} were verified in
the first paragraph. If the definition exists, it gives
\(\DN^{[1]}=\DN\). If it fails, that theorem gives both
\(\DB^{[1]}\not\subseteq\DN^{[1]}\) and
\(\DN^{[1]}\ne\DN\). The example of squares supplies the opposite
noninclusion even for \(\DB\). These are precisely (i) and (ii).
\end{proof}

\begin{example}[The integers]\label{ex:integers}
In \(\Z\) one has the elementary equivalence
\[
    t\ne0 \quad\Longleftrightarrow\quad
      \exists u,v\in\Z\qquad t=(2u+1)(3v+1).
\]
Neither factor on the right can vanish. Conversely, for nonzero
\(t\) write \(t=2^e a\) with \(a\) odd. Choose
\(\delta\in\{1,-1\}\) so that \(\delta 2^e\equiv1\pmod3\),
which is possible because \(2^e\) is prime to \(3\).
Now \(\delta a\) is odd and
\(t=(\delta a)(\delta 2^e)\) has the required form.
The right side gives one polynomial equation with two integer
witnesses. Since \(\Z\) is orderable, case (i) of
Theorem~\ref{t:orderable} applies. Thus
\[
       \mathsf{P}_{\Z}\subseteq\mathsf{NBP}_{\Z}\subsetneq
       \mathsf{NP}_{\Z}^{[1]}=\mathsf{NP}_{\Z},
       \qquad\text{hence}\qquad \mathsf{P}_{\Z}\ne\mathsf{NP}_{\Z}.
\]
This construction works for the nonunit \(-2\) in
Example~\ref{ex:failed}, with \(u=0,\ v=-1\).
\end{example}

\begin{example}[An orderable domain with incomparable one-test classes]
Let \(D=\Q[t_1,t_2,\ldots]\) be the polynomial ring in countably
many indeterminates. This domain is orderable. One direct order
declares a nonzero polynomial positive when its largest monomial
has positive coefficient. Compare two distinct monomials at the
largest variable index where the exponents differ, putting the
larger exponent last. This is a total order on monomials preserved
by multiplication by a fixed monomial. Leading coefficients
therefore multiply under products, and sums of positive polynomials
are positive. This defines a compatible order on \(D\).

If \(J(T,z)\) as in Definition~\ref{d:nonzero} existed, its finitely
many coefficients would involve only finitely many indeterminates.
Choose \(t_j\) absent from all of them. Since \(t_j\ne0\), some
tuple \(z\) in \(D\) would satisfy \(J(t_j,z)=0\). The endomorphism
of \(D\) sending \(t_j\) to \(0\) and fixing every other
indeterminate fixes the coefficients of \(J\). Applying it to
this equality gives a witness for \(0\ne0\), a contradiction.
Thus case (ii) of Theorem~\ref{t:orderable} occurs. Although the
one-test witness classes are incomparable, the square problem
still gives \(\DP\subseteq\DB\subsetneq\DN\) and hence
\(\DP\ne\DN\).
\end{example}

\begin{corollary}[Unrestricted separation for infinite domains]\label{c:otherdomains}
Let \(D\) be an infinite integral domain other than an algebraically
closed field. Then
\[
          \DP\subseteq\DB\subsetneq\DN,
          \qquad\text{hence}\qquad \DP\ne\DN .
\]
In fact, \(\DN^{[1]}\setminus\DB\) is nonempty.
If the fraction field of \(D\) is not algebraically closed,
the test bounds and the dichotomy of
Theorem~\ref{t:orderable} also hold for \(D\).
\end{corollary}
\begin{proof}
If \(D\) is a field, it is infinite and not algebraically closed
by hypothesis. Theorem~\ref{t:fields} therefore supplies a problem
in \(\DN^{[1]}\setminus\DB\).

If \(D\) is not a field, fix a nonzero nonunit \(a\in D\). Consider
the unary problem of membership in the principal ideal \(aD\).
The test \(x=az\) with witness \(z\in D\) places this problem in
\(\DN^{[1]}\). Multiplication by \(a\) is injective by cancellation,
so \(aD\) is infinite. Its translate \(1+aD\) is also infinite and
is disjoint from \(aD\), since \(1\notin aD\). As \(D\) is an
infinite domain, Lemma~\ref{l:dense} excludes every Boolean
polynomial-time verifier for this problem. This argument applies
even when the fraction field of \(D\) is algebraically closed.

In either case \eqref{eq:basic-inclusions} gives
\(\DP\subseteq\DB\subsetneq\DN\), so \(\DP\ne\DN\).
For the additional test bounds, suppose now that the fraction
field of \(D\) is not algebraically closed. This and the infinitude
of \(D\) verify the hypotheses of Theorems~\ref{t:two}
and~\ref{t:criterion}. The former gives the two-test equalities
and \eqref{eq:two-boolean}. The latter, together with the problem
in \(\DN^{[1]}\setminus\DB\) just exhibited, gives alternatives
\textup{(i)} and \textup{(ii)} exactly as in the proof of
Theorem~\ref{t:orderable}.
\end{proof}

\subsection{What changes in the complex results?}

We use the witness conventions of Definition~\ref{d:classes}.
The last column allows polynomially many equality tests.
\begin{center}
\small
\renewcommand{\arraystretch}{1.4}
\begin{tabular}{@{}lll@{}}
\toprule
Domain and hypothesis & At most one test & Unrestricted\\
\midrule
\(\C\) & \(\Po\subsetneq\No\subsetneq\Bo\) & \(\Pc\) vs.\ \(\Npc\) open\\
Infinite field \(K\) not algebraically closed
 & \(\KP^{[1]}\subsetneq\KB^{[1]}\subsetneq\KN^{[1]}\) & \(\KP\ne\KN\)\\
Orderable \(D\) satisfying Definition~\ref{d:nonzero}
 & \(\DP^{[1]}\subsetneq\DB^{[1]}\subsetneq\DN^{[1]}\) & \(\DP\ne\DN\)\\
Other orderable \(D\)
 & \(\DB^{[1]},\DN^{[1]}\) incomparable & \(\DP\ne\DN\)\\
\bottomrule
\end{tabular}
\end{center}
In the last row, both witness classes contain \(\DP^{[1]}\).
Their incomparability makes both inclusions strict. The last three
rows use the unrestricted Boolean lower bounds of
Theorems~\ref{t:fields} and~\ref{t:orderable} together with
\eqref{eq:unrestricted-consequence}. In the first row the
Boolean lower bound concerns only one test.

The distinction affects the decision problems of the earlier
sections. Over \(\C\), Proposition~\ref{p:path} forces all
irreducible factors of an exact comparison to come from the
defining equation. Over an orderable domain,
\[
             N_n(x)\left(1+\sum_{i=1}^n x_i^2\right)
\]
has precisely the Nullsack zero set on \(D^n\). The additional
factor never vanishes there. Thus the formal product bound in
Proposition~\ref{p:domains} does not by itself give the same
decision lower bound over \(D\).

The distinction is visible even in the cyclic problem. Choose
\(T=-1,\ a=s=Y=0\) in \eqref{eq:cyc}. Since \(M\) is even,
no \(w\) in an orderable domain satisfies \(w^M=-1\).
Nevertheless \(E_k=0\) at these data, since setting \(a=s=0\)
in the integer polynomial \eqref{eq:E} gives \(Y^M\).
The complex equation and the existential question over the
smaller domain have different answers.

Finally, suppose that \(D\) is infinite and \(\operatorname{Frac}(D)\)
is not algebraically closed. Then \(D\) cannot be an algebraically
closed field, so Corollary~\ref{c:otherdomains} gives \(\DP\ne\DN\).
The question whether \(\DP\ne\DB\) is separate. Under these same
hypotheses Theorem~\ref{t:two} gives
\[
          \DP\ne\DB
              \quad\Longleftrightarrow\quad
          \DP\ne\DB^{[2]} .
\]
The right-hand side still allows the deterministic program
polynomially many adaptive comparisons. The example of the
punctured line is already decidable with two deterministic tests
and cannot witness this separation. In particular, over orderable
domains we obtain \(\DP\ne\DN\) while the comparison of \(\DP\)
with \(\DB\) remains open in this work. We make no separation
claim for real machines equipped with order tests.

\phantomsection
\pdfbookmark[1]{Author addresses}{addresses}
\section*{Author addresses}

\noindent\textbf{Mihai Prunescu}\\
Research Center for Logic, Optimization and Security (LOS), Faculty of
Mathematics and Computer Science, University of Bucharest, Academiei 14,
RO-010014 Bucharest, Romania\\
\href{mailto:mihai.prunescu@gmail.com}{\texttt{mihai.prunescu@gmail.com}}

\smallskip
\noindent Simion Stoilow Institute of Mathematics of the Romanian Academy,
Research Unit 5, P.O. Box 1-764, RO-014700 Bucharest, Romania\\
\href{mailto:mihai.prunescu@imar.ro}{\texttt{mihai.prunescu@imar.ro}} 

\medskip

\noindent\textbf{Radu Negulescu}\\
Independent Researcher\\
\href{mailto:radu.negulescu@uwaterloo.ca}{\texttt{radu.negulescu@uwaterloo.ca}},
\href{mailto:rnegules@gmail.com}{\texttt{rnegules@gmail.com}}

\medskip
\noindent\textit{Preparation note.}
OpenAI's ChatGPT assisted in developing the arguments, checking
calculations and preparing the manuscript.

\phantomsection
\pdfbookmark[1]{References}{refs}

\end{document}